\documentclass[12pt,a4paper,oneside]{article}
\usepackage[utf8]{inputenc}
\usepackage[T1]{fontenc}
\usepackage[english]{babel}
\usepackage{amsthm,amsmath,amssymb}
\usepackage{xcolor}
\usepackage[colorlinks=true, linkcolor=blue]{hyperref}
\usepackage[english]{cleveref}
\usepackage{caption,subcaption}

\newcommand{\Dmd}{\Diamond}

\usepackage{thmtools}

\newcommand{\mkTheorem}[4]{
  \declaretheorem[#4,name=#2,refname={#2,#3},Refname={#2,#3}]{#1}
}

\mkTheorem{definition}{Definition}{Definitions}{style=definition,numbered=no}
\mkTheorem{theorem}{Theorem}{Theorems}{numberwithin=section}
\mkTheorem{proposition}{Proposition}{Propositions}{sibling=theorem}
\mkTheorem{lemma}{Lemma}{Lemmas}{sibling=theorem}
\mkTheorem{corollary}{Corollary}{Corollaries}{sibling=theorem}
\mkTheorem{example}{Example}{Examples}{style=remark,numbered=no}
\crefname{equation}{}{}
\Crefname{equation}{}{}
\crefname{enumi}{}{}
\Crefname{enumi}{}{}
\crefname{section}{\S}{\S\S}
\crefname{figure}{Figure}{Figures}

\usepackage{multicol}
\usepackage{wrapfig}
\usepackage{graphicx}
\usepackage{centernot}

\usepackage{cases}

\newcommand{\E}[1]{\exists #1\,}
\newcommand{\A}[1]{\forall #1\,}

\makeatletter
\let\oldvec\vec
\renewcommand\vec[1]{%
    \renewcommand\sp{\ifx t#1\mskip1.4\thinmuskip\else\mskip0.7\thinmuskip\fi}%
    \oldvec{#1}%
    \@ifnextchar){\sp}{%
        \@ifnextchar'{\sp}{%
            \@ifnextchar]{\sp}{}%
        }%
    }%
}
\makeatother

\usepackage{stmaryrd} % for \llbracket

\usepackage{enumitem}
\setlist[enumerate, 1]{label=(\roman*)}

\usepackage{csquotes}
\usepackage[
    backend=biber,
    style=alphabetic,
    maxalphanames=4,
    maxbibnames=99,
    isbn=false
]{biblatex}
\usepackage{tikz}
\usetikzlibrary{shapes.geometric,arrows.meta,positioning,calc,decorations.markings,hobby}
\usetikzlibrary{3d,trees}
\usepackage{tikz-cd}

\author{Lev Dvorkin\thanks{The author is a winner of the ``Junior Leader''
competition grant held by the ``BASIS'' Foundation for the Development of
Theoretical Physics and Mathematics.}}
\title{Lyndon interpolation and\\amalgamation properties}
\date{\today}

\DeclareMathOperator{\Th}{Th}
\mkTheorem{claim}{Claim}{Claims}{sibling=theorem}

\begin{document}
  \maketitle
  \begin{abstract}
    It is well known that a normal modal logic has the Craig interpolation property iff the variety
    of its algebras has the superamalgamation property. Maksimova asked whether the Lyndon
    interpolation property (LIP) admits a similar characterization. We solve this problem by
    characterizing LIP for normal modal logics in algebraic and frame-theoretic terms. We also show
    that the same conditions are sufficient for LIP in the class of all monotone logics. On the
    frame-theoretic side, our construction generalizes bisimulation products. In particular, we show
    that variable-free formulas and formulas of the form $\alpha(p) \to \Dmd p$, where $\alpha$ is
    positive, are preserved under minimal bisimulation products; consequently, every extension of
    the least monotone logic EM by such formulas has LIP.
  \end{abstract}

  \section{Introduction}
  \label{s:intro} A logic $\Lambda$ has the \emph{Craig interpolation property (CIP)} if, for every
  $\Lambda$-derivable implication $\alpha \to \beta$, there is a formula $\gamma$ whose variables
  are common to $\alpha$ and $\beta$ such that
  $\Lambda \vdash (\alpha \to \gamma) \wedge (\gamma \to \beta)$. The \emph{Lyndon interpolation
  property (LIP)} strengthens CIP by requiring that every variable occurring positively (negatively)
  in $\gamma$ occurs positively (negatively) in both $\alpha$ and~$\beta$.

  Maksimova~\cite{Maks77,Maks79} established the fundamental connection between interpolation
  properties of superintuitionistic and modal logics and amalgamation properties of corresponding
  varieties of algebras. Consider a \emph{span} of modal or Heyting algebras, i.e., a diagram of the
  form ${\mathfrak{A}_1 \overset{f_1}{\hookleftarrow} \mathfrak{A}_0 \overset{f_2}{\hookrightarrow}
  \mathfrak{A}_2}$. An algebra $\mathfrak{A}$ together with embeddings
  $g_k : \mathfrak{A}_k \hookrightarrow \mathfrak{A}$, $k = 1, 2$, is an \emph{amalgam} of this span
  if $g_1f_1 = g_2f_2$. An amalgam $\mathfrak{A}, g_1, g_2$ is a \emph{superamalgam} if, for
  $\{i, j\} = \{1, 2\}$, $a_i \in A_i$, and $a_j \in A_j$,
  \begin{gather}
    g_i(a_i) \leq g_j(a_j) \Rightarrow \E{ a_0 \in A_0}(a_i \leq f_i(a_0) \text{ and } f_j(a_0) \leq
    a_j). \label{eq:supap}
  \end{gather}
  A class of algebras $\mathfrak{C}$ has the \emph{amalgamation (superamalgamation) property} if
  every span $\mathfrak{A}_1 \hookleftarrow \mathfrak{A}_0 \hookrightarrow \mathfrak{A}_2$ with
  $\mathfrak{A}_0, \mathfrak{A}_1, \mathfrak{A}_2 \in \mathfrak{C}$ has an amalgam (respectively, a
  superamalgam) $\mathfrak{A} \in \mathfrak{C}$. We denote these notions by AP and SupAP.
  Maksimova's results yield the following correspondences:
  \begin{itemize}
    \item a superintuitionistic logic has CIP $\Leftrightarrow$ its variety has AP;
    \item a normal modal logic has CIP $\Leftrightarrow$ its variety has SupAP;
    \item in the modal setting, AP corresponds to a weaker \emph{interpolation property for
          deducibility}.
  \end{itemize}
  Related connections between interpolation and amalgamation have been established for broad classes
  of algebraizable logics~\cite{Madarasz98,Madarasz99}, and studied in particular settings such as
  substructural logics~\cite{KiharaOno10} and many-valued logics~\cite{Montagna06}. More general
  correspondences have been investigated within the framework of abstract algebraic
  logic~\cite{CzelakowskiPigozzi99}.

  The Lyndon interpolation property was also studied for families of superintuitionistic and modal
  logics~\cite{Maks82,Shamkanov11,Maks14,Kuzn16}. Recently, Kurahashi~\cite{Kur25} completed the
  classification of superintuitionistic logics with LIP and showed that all seven
  superintuitionistic logics with CIP have LIP. In contrast, for modal logics, LIP is strictly
  stronger than CIP~\cite{Maks82}. A characterization of LIP in terms of amalgamation properties was
  posed as an open problem in~\cite{Maks91}. In this paper, we solve it in the normal modal case.

  The main idea behind the algebraic characterization of LIP developed in~\cref{s:alg} is the
  following: in CIP, an interpolant $\gamma$ must have only variables common to $\alpha$ and
  $\beta$; formulas satisfying this requirement form a modal subalgebra of the Lindenbaum--Tarski
  algebra. In contrast, LIP imposes a polarity-based condition on $\gamma$ and the set of all
  formulas satisfying it is no longer closed under negation. However, it is still closed under
  positive connectives, including $\Dmd$ and $\Box$. This suggests replacing the common algebra
  $\mathfrak{A}_0$ in the span
  $\mathfrak{A}_1 \hookleftarrow \mathfrak{A}_0 \hookrightarrow \mathfrak{A}_2$ by a common modal
  lattice (i.e., a bounded distributive lattice enriched by modal operators). Adopting the
  superamalgamation condition for such spans in a suitable way, we obtain a new lattice
  superamalgamation property (LSupAP). Then, arguing similarly to Maksimova, one can show that a
  normal modal logic has LIP iff its variety has LSupAP. Moreover, LSupAP is sufficient for LIP in
  the class of all monotone logics. We also obtain an equivalent characterization in terms of
  amalgamation of subordinations between modal algebras. This formulation is useful for developing
  the frame-theoretic counterpart of the result.
  
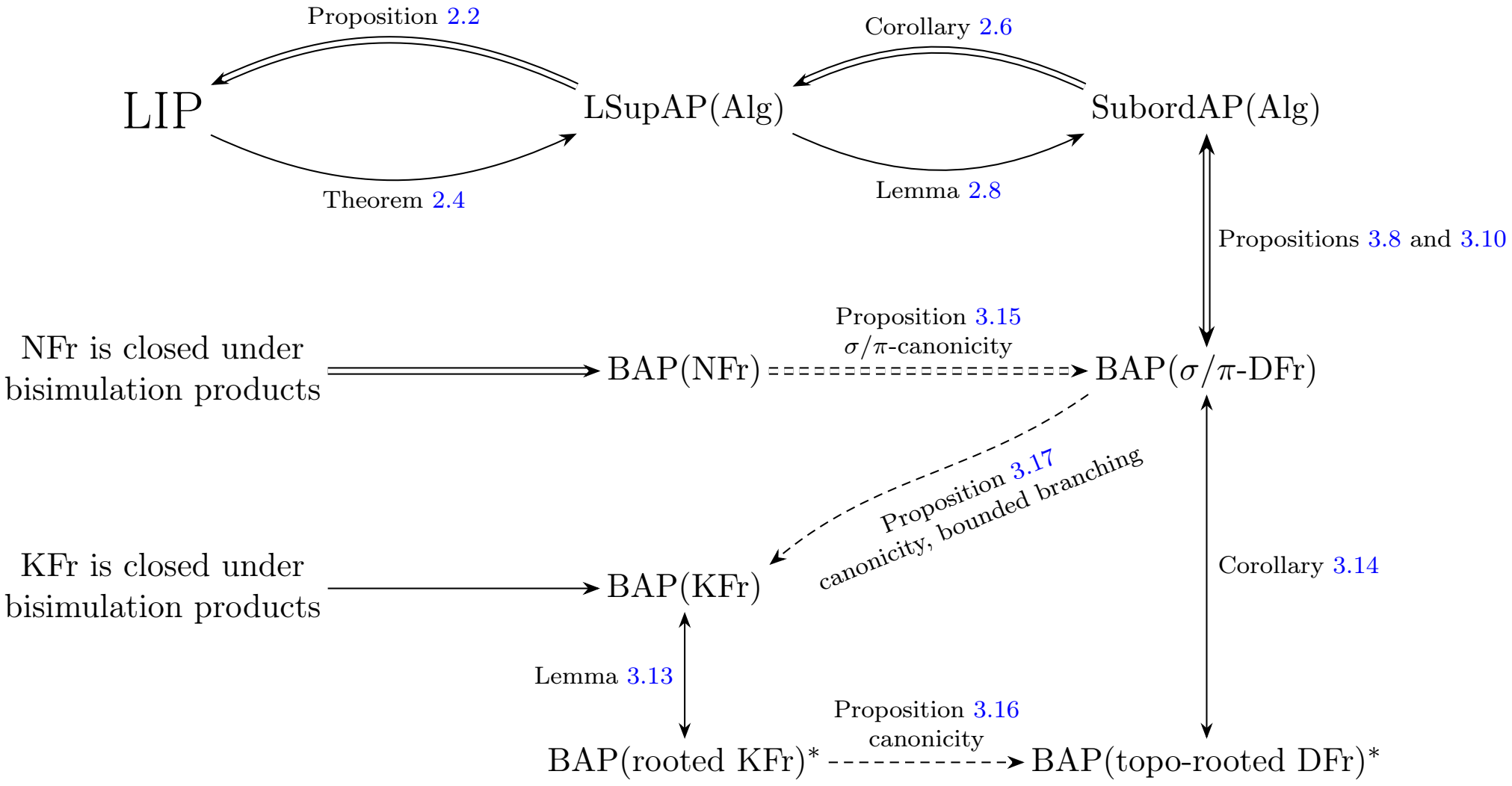
\begin{figure}[h]
    \centering
    \resizebox{\linewidth}{!}{
      \begin{tikzpicture}[
  dx/.style={shift={(#1,0)}},
  dx/.value required,
  dy/.style={shift={(0,#1)}},
  dy/.value required,
  x=1cm,y=1cm,
  >=Stealth,
  every node/.style={font=\small, inner sep=2pt},
  property/.style={align=center},
  lab/.style={
    font=\scriptsize,
    fill=white,
    inner sep=1.5pt,
    align=center
  },
  % Monotone implication: double stroke.
  mono/.style={
    -{Stealth[length=2mm]},
    double, double distance=1.5pt,
    line width=.5pt
  },
  % Normal implication: single stroke.
  norm/.style={
    -{Stealth[length=2mm]},
    line width=.5pt
  },
  mono cond/.style={mono,densely dashed},
  norm cond/.style={norm,densely dashed},
  immediate/.style={
    -{Stealth[length=2mm]},line width=.65pt
  }
]

% ============================================================
% COLUMN 1: LIP AND PRODUCT CLOSURE
% ============================================================
\node[property] (lip) at (0,5) {\Large LIP};

\node[property] (nfrclosed) at ([dy=-3]lip)
  {$\mathrm{NFr}$ is closed under\\
   bisimulation products};

\node[property] (kfrclosed) at ([dy=-2.5]nfrclosed)
  {$\mathrm{KFr}$ is closed under\\
   bisimulation products};

% ============================================================
% COLUMN 2: LSUPAP AND FRAME BAPs
% ============================================================

\node[property] (lsup) at ([dx=6]lip)
  {$\mathrm{LSupAP}(\mathrm{Alg})$};

\node[property] (bapnfr) at (nfrclosed-|lsup)
  {$\mathrm{BAP}(\mathrm{NFr})$};

\node[property] (bapkfr) at (kfrclosed-|lsup)
  {$\mathrm{BAP}(\mathrm{KFr})$};

\node[property] (rootkfr) at ([dy=-2]bapkfr)
  {$\mathrm{BAP}(\text{rooted KFr})^{*}$};

% ============================================================
% COLUMN 3: REMAINING PROPERTIES
% ============================================================

\node[property] (subord) at ([dx=6]lsup)
  {$\mathrm{SubordAP}(\mathrm{Alg})$};

\node[property] (bapdesc) at (bapnfr-|subord)
  {$\mathrm{BAP}(\sigma/\pi\text{-DFr})$};

\node[property] (rootdfr) at (rootkfr-|subord)
  {$\mathrm{BAP}(\text{topo-rooted DFr})^{*}$};

% LSupAP -> LIP
\draw[mono]
  (lsup.north west)
  to[out=155,in=25]
  node[lab,above=2pt] {\cref{suff:alg}}
  (lip.north east);

% LIP -> LSupAP
\draw[norm]
  (lip.south east)
  to[out=-25,in=-155]
  node[lab,below=2pt] {\cref{crit:alg}}
  (lsup.south west);

% SubordAP -> LSupAP.
\draw[mono]
  (subord.north west)
  to[out=155,in=25]
  node[lab,above=2pt] {\cref{SubordAP-to-LSupAP}}
  (lsup.north east);

% LSupAP -> SubordAP.
\draw[norm]
  (lsup.south east)
  to[out=-25,in=-155]
  node[lab,below=2pt] {\cref{l:crit-subord}}
  (subord.south west);

% SubordAP <-> DFr BAP
\draw[mono,<->]
  (subord.south)
  --
  node[lab,right=2pt] {\cref{l:126,l:162}}
  (bapdesc.north);

% Products -> BAP
\draw[mono]
  (nfrclosed.east) -- (bapnfr.west);
\draw[norm]
  (kfrclosed.east) -- (bapkfr.west);

% NFr BAP -> DFr BAP
\draw[mono cond]
  (bapnfr.east)
  --
  node[lab,above=2pt]
    {\cref{suff:bisim-can}\\$\sigma/\pi$-canonicity}
  (bapdesc.west);

% KFr BAP -> rooted KFr
\draw[norm, <->]
  (bapkfr.south)
  --
  node[lab,left=2pt]
    {\cref{l:root-dec}}
  (rootkfr.north);

% Rooted Kripke BAP -> topo-rooted descriptive BAP.
\draw[norm cond]
  (rootkfr.east)
  --
  node[lab,above=2pt]
    {\cref{suff:bisim-can-norm}\\canonicity}
  (rootdfr.west);

% DFr BAP -> rooted DFr BAP
\draw[norm,<->]
  (bapdesc.south)
  to
  node[lab,right=2pt] {\cref{crit:bisim-root}}
  (rootdfr.north);

% DFr BAP -> KFr BAP
\draw[norm cond]
  (bapdesc.south west)
  to[out=-145,in=40]
  node[lab,pos=.4,below=5pt,sloped]
    {\cref{crit:branch}\\canonicity, bounded branching}
  (bapkfr.north east);

% \begin{scope}[shift={(0,-4.5)}]

%   % Legend box
%   \draw[black!25, rounded corners=3pt, line width=.4pt]
%     (-0.25,-1.35) rectangle (9.15,0.95);

%   % % Small legend title (optional; remove if you prefer no title)
%   % \node[anchor=north west, font=\scriptsize\itshape, text=black!70]
%   %   at (-0.05,0.88) {Legend};

%   % Column headers: logic class
%   \node[anchor=center, font=\scriptsize] at (3.3,0.45)
%     {monotone logics};
%   \node[anchor=center, font=\scriptsize] at (7.9,0.45)
%     {normal logics};

%   % Row labels: conditionality
%   \node[
%     anchor=west,
%     font=\scriptsize,
%     text width=2.4cm,
%     align=left
%   ] at (0,-0.15)
%     {unconditional};

%   \node[
%     anchor=west,
%     font=\scriptsize,
%     text width=2.4cm,
%     align=left
%   ] at (0,-0.95)
%     {under additional hypotheses};

%   % Monotone column
%   \draw[mono]      (2.8,-0.15) -- (3.8,-0.15);
%   \draw[mono cond] (2.8,-0.95) -- (3.8,-0.95);

%   % Normal column
%   \draw[norm]      (7.4,-0.15) -- (8.4,-0.15);
%   \draw[norm cond] (7.4,-0.95) -- (8.4,-0.95);

% \end{scope}

% Footnote below the legend box
\node[
  anchor=west,
  font=\small,
  align=left
] at (0,-3.4)
  {$^{*}$ Bisimulating frames are (topo-)rooted, but amalgams need not be.};

% \draw[black!80,dotted,step=.5]
%       (current bounding box.south west) grid (current bounding box.north east);
% \draw[black!30,step=2]
%       (current bounding box.south west) grid (current bounding box.north east);

\end{tikzpicture}
    }
    \caption{Overview of amalgamation properties and their connections. Double arrows denote
    implications established for arbitrary monotone logics, single arrows denote those established
    for normal logics. Dashed arrows denote implications requiring additional conditions.}
    \label{fig:roadmap}
  \end{figure}

  In~\cref{s:frames}, we pass from algebraic to frame semantics. We show that, under
  J\'onsson--Tarski duality, subordinations between modal algebras correspond to closed
  bisimulations between descriptive frames. This correspondence yields a dual characterization of
  modal logics with LIP in terms of amalgamation of closed bisimulations between descriptive frames.
  For non-normal monotone logics, we use Hansen's $\sigma$- and $\pi$-dualities to transfer the
  sufficient condition and obtain its formulation in terms of closed bisimulations between
  ($\sigma$- and $\pi$-) descriptive neighborhood frames.

  In~\cref{s:bisim-products}, we study the connections between amalgamation of bisimulations and
  bisimulation products introduced by Marx~\cite[\S 5]{Marx95} and extended to the monotone case by
  Hansen~\cite[\S 9]{Han03}. In particular, for canonical logics, preservation under bisimulation
  products implies amalgamation of bisimulations and, hence, LIP. We prove that all variable-free
  formulas and formulas of the form $\alpha(p) \to \Dmd p$, where $\alpha$ is positive, are
  preserved under minimal bisimulation products. Since, by \cite[Theorem 10.34]{Han03}, these
  formulas are $\sigma$-canonical, we conclude that every logic axiomatizable over $\mathrm{EM}$ by
  such formulas has LIP.

  In~\cref{s:appendix}, we compare the algebraic criteria for CIP and LIP involving finitely
  generated rooted algebras and show that the distinction between amalgamation of subordinations and
  superamalgamation of lattice spans is essential in this setting.

  The main connections between the properties considered in this paper are summarized
  in~\cref{fig:roadmap}.
 \section{Algebraic characterization of logics with LIP}
  \label{s:alg}
  \subsection{Preliminaries}
    \subsubsection{Modal formulas and logics}
      \label{sss:form} Let $\nu$ be some set of variables. Unless stated otherwise, we assume that
      $\nu$ is countably infinite. A \emph{literal} is a variable $p \in \nu$ or its negation
      $\neg p$. Negation $\neg l$ of a literal $l$ is defined in an obvious way. For a set of
      literals $\tau$, we denote $\neg\tau := \{\neg l \mid l \in \tau\}$ and
      $\tau^\pm := \tau \cup \neg\tau$.

      \emph{Modal formulas} are built from literals $l \in \nu^\pm$ and constants $\bot$, $\top$
      using binary connectives $\wedge$, $\vee$ and unary connectives $\Dmd$, $\Box$. The set of all
      formulas with variables from $\nu$ is denoted by $\mathrm{Fm}_\nu$. Negation of a formula is
      defined recursively by duality laws. The connectives $\to$ and $\leftrightarrow$ are
      considered as abbreviations.

      For a formula $\varphi$, we denote by ${\rm vars}(\varphi)$ and ${\rm lits}(\varphi)$ the sets
      of all variables and literals from $\varphi$ respectively. Notice that the formula $\neg p$
      contains $p$ as a variable but not as a literal, whence
      $p \in {\rm vars}(\neg p) \setminus {\rm lits}(\neg p)$. A formula $\alpha$ is \emph{positive}
      if ${\rm lits}(\alpha) = {\rm vars}(\alpha)$ (i.e., it contains no negated variables).

      In the present paper, we consider \emph{congruential modal logics}, i.e., sets of formulas
      that contain all classical tautologies and are closed under the rules of modus ponens,
      substitution, and \emph{equivalent replacement}
      $\frac{\varphi \leftrightarrow \psi}{\Box\varphi \leftrightarrow \Box\psi}$. The least logic
      is denoted by $\mathrm{E}$. For a logic $\Lambda$ and a set of formulas $\Gamma$, we denote by
      $\Lambda + \Gamma$ the least logic containing $\Lambda \cup \Gamma$.

      More generally, we will also consider \emph{modal theories}, i.e., sets of formulas
      $\Sigma \supseteq \mathrm{E}$ which are closed under the rules of modus ponens and equivalent
      replacement, but not necessarily under substitutions. A theory is
      \begin{itemize}
        \item \emph{monotone} if it extends the logic
              $\mathrm{EM} := \mathrm{E} + \{\Box(p \wedge q) \to \Box p\}$;
        \item \emph{normal} if it extends the logic $\mathrm{K} := \mathrm{E} + \{\Box\top, \Box(p
              \wedge q) \leftrightarrow \Box p \wedge \Box q\}$.
      \end{itemize}
      If $\varphi \in \Sigma$, we say that $\varphi$ is \emph{derivable in $\Sigma$} and write
      $\Sigma \vdash \varphi$.

    \subsubsection{Algebraic semantics}
      A \emph{modal algebra} $\mathfrak{A}$ is a Boolean algebra $\mathfrak{A}^\circ$ with a unary
      operator $\Box$. We denote the common carrier of $\mathfrak{A}$ and $\mathfrak{A}^\circ$ by
      $A$. We allow trivial algebras. The dual operator $\neg\Box\neg$ is denoted by $\Dmd$. A
      \emph{valuation} on $\mathfrak{A}$ is a function $\vartheta : \nu \to A$. $\vartheta$ is
      extended uniquely to a homomorphism from the algebra of formulas $\mathfrak{Fm}_\nu$ to
      $\mathfrak{A}$ which will be denoted by the same symbol $\vartheta$. An \emph{algebraic model
      on $\mathfrak{A}$} is a pair $\mathfrak{M} = (\mathfrak{A}, \vartheta)$, where $\vartheta$ is
      a valuation on $\mathfrak{A}$. A formula $\varphi$ is \emph{true in $\mathfrak{M}$} if
      $\vartheta(\varphi) = \top$; it is \emph{valid in $\mathfrak{A}$} if $\varphi$ is true in
      every model on $\mathfrak{A}$. We denote this by $\mathfrak{M} \vDash \varphi$ and
      $\mathfrak{A} \vDash \varphi$ respectively. For a logic $\Lambda$, $\mathfrak{A}$ is a
      \emph{$\Lambda$-algebra} if $\mathfrak{A} \vDash \Lambda$ (i.e. $\mathfrak{A} \vDash \varphi$
      for all $\varphi \in \Lambda$). The class of all $\Lambda$-algebras is denoted by
      $\mathrm{Alg}(\Lambda)$.

      For an algebra $\mathfrak{A}$, the set of all formulas valid in $\mathfrak{A}$ is a logic,
      which is denoted by $\mathrm{Log\,} \mathfrak{A}$. For an algebraic model $\mathfrak{M}$, the
      set of all formulas true in $\mathfrak{M}$ is a theory, which is denoted by
      $\Th \mathfrak{M}$. Conversely, if $\Sigma \subseteq \mathrm{Fm}_\nu$ is a modal theory, then
      the equivalence relation
      \begin{gather*}
        \varphi \sim_\Sigma \psi :\Leftrightarrow \Sigma \vdash \varphi \leftrightarrow \psi
      \end{gather*}
      is a congruence on $\mathfrak{Fm}_\nu$. The quotient structure
      $\mathfrak{A}_\Sigma := \mathfrak{Fm}_\nu/{\sim}_\Sigma$ is a modal algebra, which is called
      the \emph{Lindenbaum-Tarski} algebra of $\Sigma$. Then
      $\Sigma = \Th (\mathfrak{A}_\Sigma, \vartheta_\Sigma)$, where
      $\vartheta_\Sigma(p) := [p]_\Sigma$. Moreover, every logic $\Lambda \subseteq \Sigma$ is valid
      in $\mathfrak{A}_\Sigma$. In particular, $\Lambda = \mathrm{Log\,} \mathfrak{A}_\Lambda$.

      A modal algebra $\mathfrak{A} = (\mathfrak{A}^\circ, \Box)$ is called
      \begin{itemize}
        \item \emph{monotone} if $\Box$ preserves the natural ordering $\leq$ on
              $\mathfrak{A}^\circ$;
        \item \emph{normal} if $\Box$ preserves $\wedge$ and $\top$.
      \end{itemize}
      Clearly, $\mathfrak{A}$ is monotone/normal iff $\mathrm{Log\,} \mathfrak{A}$ is
      monotone/normal and every normal algebra is monotone.

      Let $\mathfrak{A} = (\mathfrak{A}^\circ, \Box)$ be a normal modal algebra.
      $\nabla \subseteq A$ is a \emph{normal filter} on $\mathfrak{A}$ if it is a filter on its
      Boolean reduct and $\Box\nabla \subseteq \nabla$ (i.e., $\Box a \in \nabla$ for all
      $a \in \nabla$). In this case, if $(a \leftrightarrow b) \in \nabla$, then
      $(\Box a \leftrightarrow \Box b) \in \nabla$. Thus, the quotient modal algebra
      $\mathfrak{A}/\nabla$ is well-defined.
  \subsection{Interpolation and amalgamation properties}
    Using the notation of~\cref{sss:form}, we can state the Craig and Lyndon interpolation
    properties as follows: a logic $\Lambda$ has CIP (LIP) iff, for every $\Lambda$-derivable
    implication $\alpha \to \beta$, there is a formula $\gamma$ such that
    ${\rm vars}(\gamma) \subseteq {\rm vars}(\alpha) \cap {\rm vars}(\beta)$
    (${\rm lits}(\gamma) \subseteq {\rm lits}(\alpha) \cap {\rm lits}(\beta)$) and both
    $\alpha \to \gamma$ and $\gamma \to \beta$ are derivable in $\Lambda$.

    Although LIP is sometimes considered for non-monotone logics (e.g., for $\mathrm{E}$ in
    \cite{TIJ25}), the convention that $\Box$ and $\Dmd$ preserve polarity is unjustified for
    arbitrary congruential logics. This is particularly evident in the case of
    $\mathrm{E} + \{\Box p \leftrightarrow \neg p\}$. Since our aim is to obtain general
    characterizations of LIP, we restrict our attention to monotone logics.

    A \emph{modal lattice} $\mathfrak{L}$ is a bounded distributive lattice
    $(L, \bot, \top, \vee, \wedge)$ with two unary operators $\Dmd$ and $\Box$.
    \begin{definition}
      Consider a span $\mathfrak{A}_1 \overset{f_1}{\hookleftarrow} \mathfrak{L}_0
      \overset{f_2}{\hookrightarrow} \mathfrak{A}_2$, where $\mathfrak{A}_1, \mathfrak{A}_2$ are
      modal algebras, $\mathfrak{L}_0$ is a modal lattice, and $f_1, f_2$ are modal lattice
      embeddings. We say that a modal algebra $\mathfrak{A}$ with modal algebra
      embeddings\footnote{Henceforth, $k$ ranges over $\{1,2\}$ and is implicitly universally
      quantified unless otherwise specified.} $g_k : \mathfrak{A}_k \hookrightarrow \mathfrak{A}$ is
      a \emph{superamalgam} of this span if $g_1f_1(a_0) \leq g_2f_2(a_0)$ for $a_0 \in L_0$ and,
      for all $a_1 \in A_1$, $a_2 \in A_2$,
      \begin{gather}
        g_1(a_1) \leq g_2(a_2) \Rightarrow \E{ a_0 \in L_0}(a_1 \leq f_1(a_0) \text{ and } f_2(a_0)
        \leq a_2). \label{eq:lsupap}
      \end{gather}
      A class of algebras $\mathfrak{C}$ has the \emph{lattice superamalgamation property (LSupAP)}
      if every lattice span between algebras from $\mathfrak{C}$ (i.e., a span
      $\mathfrak{A}_1 \hookleftarrow \mathfrak{L}_0 \hookrightarrow \mathfrak{A}_2$ with
      $\mathfrak{A}_1, \mathfrak{A}_2 \in \mathfrak{C}$) has a superamalgam in $\mathfrak{C}$ (i.e.,
      a superamalgam $\mathfrak{A}, g_1, g_2$ with $\mathfrak{A} \in \mathfrak{C}$).
    \end{definition}
    Let us consider an example with Boolean algebras (equivalently, one may assume that $\Box$ maps
    every element to $\top$). Let $\mathfrak{A}$ be the four-element algebra
    $\{ \bot, a, \neg a, \top \}$, $\mathfrak{L}$ be its sublattice $\{ \bot, a, \top \}$. Then the
    smallest superamalgam of the span
    $\mathfrak{A} \hookleftarrow \mathfrak{L} \hookrightarrow \mathfrak{A}$ with identical
    embeddings has eight elements:
    
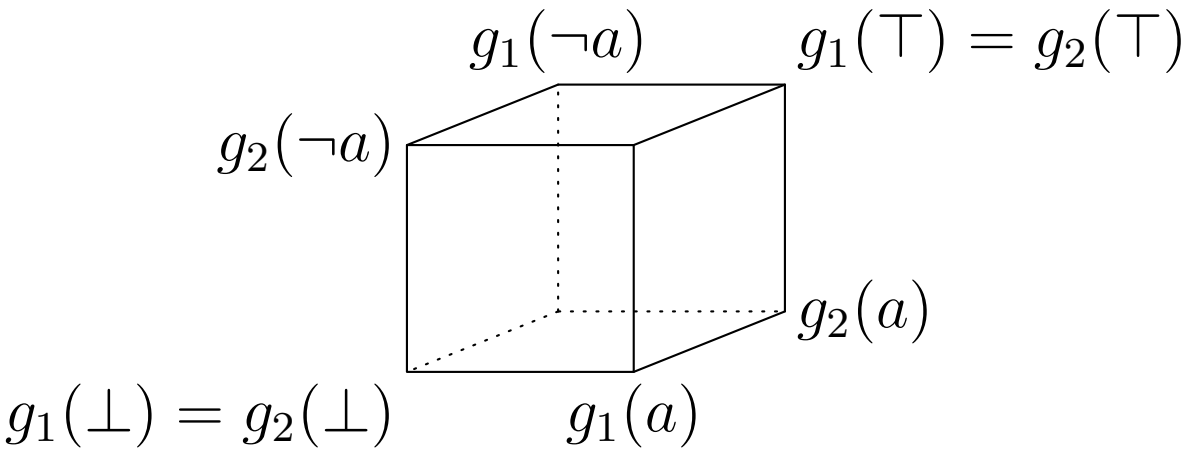
\begin{center}
      \begin{tikzpicture}[
  node distance=1.5cm,
  vertex/.style={
    coordinate,
    label distance=4pt
  },
  edge/.style={
    line cap=round,
    line join=round,
  },
  hidden/.style={
    edge,
    dotted
  },
  lbl/.style={
    inner sep=2pt
  }
]
  % Front face
  \node[vertex,
    label={[lbl]below left:$g_1(\bot)=g_2(\bot)$}
  ] (fbl) {};

  \node[vertex, right=of fbl,
    label={[lbl]below:$g_1(a)$}
  ] (fbr) {};

  \node[vertex, above=of fbl,
    label={[lbl]left:$g_2(\neg a)$}
  ] (ftl) {};

  \node[vertex, right=of ftl] (ftr) {};

  % Back face (shifted up-right relative to front face)
  \node[vertex, above right=0.4cm and 1cm of fbl] (bbl) {};

  \node[vertex, right=of bbl,
    label={[lbl]right:$g_2(a)$}
  ] (bbr) {};

  \node[vertex, above=of bbl,
    label={[lbl]above:$g_1(\neg a)$}
  ] (btl) {};

  \node[vertex, right=of btl,
    label={[lbl]above right:$g_1(\top)=g_2(\top)$}
  ] (btr) {};

  % Cube edges
  % Visible edges
  \draw[edge] (fbl) -- (fbr) -- (ftr) -- (ftl) -- cycle;
  \draw[edge] (bbr) -- (btr) -- (btl);
  \draw[edge] (fbr) -- (bbr);
  \draw[edge] (ftr) -- (btr);
  \draw[edge] (ftl) -- (btl);

  % Hidden (occluded) edges at back-bottom-left
  \draw[hidden] (bbl) -- (fbl);
  \draw[hidden] (bbl) -- (bbr);
  \draw[hidden] (bbl) -- (btl);
\end{tikzpicture}

    \end{center}
    Note that $a \in L$ and $\neg a \notin L$ force $g_1(a) \leq g_2(a)$ and
    $g_1(\neg a) \nleq g_2(\neg a)$, hence $g_1(a) < g_2(a)$.

    For a span $\mathfrak{A}_1 \overset{f_1}{\hookleftarrow} \mathfrak{A}_0
    \overset{f_2}{\hookrightarrow} \mathfrak{A}_2$ with modal algebras
    $\mathfrak{A}_0, \mathfrak{A}_1, \mathfrak{A}_2$, and modal algebra embeddings $f_1, f_2$,
    superamalgams in the sense of the above definition are exactly superamalgams in the sense of the
    standard one presented in \cref{s:intro}. Indeed, for $a_0 \in A_0$,
    $g_1f_1(a_0) \leq g_2f_2(a_0)$ and $g_1f_1(\neg a_0) \leq g_2f_2(\neg a_0)$, whence
    $g_1f_1(a_0) = g_2f_2(a_0)$. Similarly, \cref{eq:lsupap} implies \cref{eq:supap} in this case.
    Thus, LSupAP is a strengthening of SupAP.

    Maksimova~\cite{Maks79} proved that a normal modal logic $\Lambda$ has CIP iff
    $\mathrm{Alg}(\Lambda)$ has SupAP. Moreover, her proof in the backward direction is applicable
    to all congruential logics. In the forward direction, Madar\'{a}sz~\cite{Madarasz98,Madarasz99}
    extended Maksimova's result to extensions of
    $\mathrm{E} + \{\Box(p \wedge q) \leftrightarrow \Box p \wedge \Box q\}$. For weaker logics
    (e.g., arbitrary monotone logics) neither a proof nor a counterexample is
    known~\cite[p.~110]{Han03}. By \cite[Proposition 6.7]{GG17ext}, for congruential $\Lambda$,
    $\mathrm{Alg}(\Lambda)$ has SupAP iff $\Lambda$ has the comprehensive interpolation property.
    However, it is unknown whether the comprehensive interpolation property is strictly stronger
    than CIP for congruential modal logics.

    We prove analogous results for LIP and LSupAP:
    \begin{itemize}
      \item for every monotone logic $\Lambda$, if $\mathrm{Alg}(\Lambda)$ has LSupAP, then
            $\Lambda$ has LIP;
      \item for normal $\Lambda$, if $\Lambda$ has LIP, then $\mathrm{Alg}(\Lambda)$ has LSupAP.
    \end{itemize}
    So, for normal logics we have a criterion: $\Lambda$ has LIP iff $\mathrm{Alg}(\Lambda)$ has
    LSupAP. We leave it open whether this criterion can be extended to non-normal logics.
  \subsection{Characterization via span amalgams}
    Let $\vartheta_1$ and $\vartheta_2$ be valuations on a modal algebra $\mathfrak{A}$, $\tau$ be a
    set of literals. We write $\vartheta_1 \leq_\tau \vartheta_2$ if, for all $l \in \tau$,
    $\vartheta_1(l) \leq \vartheta_2(l)$.
    \begin{lemma}
      \label{val-inter} Suppose that valuations $\vartheta_1$ and $\vartheta_2$ on a modal algebra
      $\mathfrak{A}$ are such that $\vartheta_1 \leq_\tau \vartheta_2$, where
      $\tau = \tau_1 \cap \tau_2$ for some sets of literals $\tau_1$ and $\tau_2$. Then there is a
      valuation $\vartheta$ on $\mathfrak{A}$ such that
      $\vartheta_1 \leq_{\tau_1} \vartheta \leq_{\tau_2} \vartheta_2$.
    \end{lemma}
    \begin{proof}
      For each variable $p$, consider two sets:
      \begin{itemize}
        \item $B^-_p$ contains $\vartheta_1(p)$ if $p \in \tau_1$ and $\vartheta_2(p)$ if
              $\neg p \in \tau_2$, and no other elements;
        \item $B^+_p$ contains $\vartheta_1(p)$ if $\neg p \in \tau_1$ and $\vartheta_2(p)$ if
              $p \in \tau_2$, and no other elements.
      \end{itemize}
      Note that, for $a^- \in B^-_p$ and $a^+ \in B^+_p$, $a^- \leq a^+$. Indeed, the only
      nontrivial inequalities are $\vartheta_1(p) \leq \vartheta_2(p)$ if $p \in \tau$ and
      $\vartheta_2(p) \leq \vartheta_1(p)$ if $\neg p \in \tau$. Both follow from
      $\vartheta_1 \leq_\tau \vartheta_2$. Therefore, putting $\vartheta(p) := \bigvee B^-_p$, we
      obtain
      \begin{gather*}
        \bigvee B^-_p = \vartheta(p) \leq \bigwedge B^+_p.
      \end{gather*}
      It is easy to see that $\vartheta_1 \leq_{\tau_1} \vartheta \leq_{\tau_2} \vartheta_2$.
    \end{proof}
    \begin{proposition}
      \label{suff:alg} Let $\Lambda$ be a monotone logic. If every lattice span between finitely
      generated $\Lambda$-algebras has a superamalgam in $\mathrm{Alg}(\Lambda)$ (in particular, if
      $\mathrm{Alg}(\Lambda)$ has LSupAP), then $\Lambda$ has LIP.
    \end{proposition}
    \begin{proof}
      Fix a $\Lambda$-derivable implication $\alpha \to \beta$. Let $\tau_1 := {\rm lits}(\alpha)$,
      $\tau_2 := {\rm lits}(\beta)$, $\tau := \tau_1 \cap \tau_2$,
      $\nu := {\rm vars}(\alpha) \cup {\rm vars}(\beta)$. Consider the Lindenbaum-Tarski algebra
      $\mathfrak{A}_\Lambda^\nu := \mathfrak{A}_{\Lambda \cap \mathrm{Fm}_\nu}$ and its modal
      sublattice $\mathfrak{L}_\Lambda^\tau$ generated by $[l]_\Lambda$, $l \in \tau$. Let a
      $\Lambda$-algebra $\mathfrak{A}$ with embeddings
      $g_k : \mathfrak{A}_\Lambda^\nu \hookrightarrow \mathfrak{A}$ be a superamalgam of the span
      ${\mathfrak{A}_\Lambda^\nu \hookleftarrow \mathfrak{L}_\Lambda^\tau \hookrightarrow
      \mathfrak{A}_\Lambda^\nu}$ (with identical embeddings).

      Consider two valuations on $\mathfrak{A}$: $\vartheta_k(p) := g_k[p]_\Lambda$ for $p \in \nu$.
      If $l \in \tau$, then $[l]_\Lambda \in L_\Lambda^\tau$, whence
      $\vartheta_1(l) = g_1[l]_\Lambda \leq g_2[l]_\Lambda = \vartheta_2(l)$. Therefore,
      $\vartheta_1 \leq_\tau \vartheta_2$. By \cref{val-inter}, there is a valuation $\vartheta$ on
      $\mathfrak{A}$ such that $\vartheta_1 \leq_{\tau_1} \vartheta \leq_{\tau_2} \vartheta_2$.
      Clearly, $\vartheta_1(\alpha) \leq \vartheta(\alpha)$ and
      $\vartheta(\beta) \leq \vartheta_2(\beta)$. Moreover,
      $\vartheta(\alpha) \leq \vartheta(\beta)$, since $\Lambda \vdash \alpha \to \beta$ and
      $\mathfrak{A} \vDash \Lambda$. Thus,
      $g_1[\alpha]_\Lambda = \vartheta_1(\alpha) \leq \vartheta_2(\beta) = g_2[\beta]_\Lambda$ and,
      by \cref{eq:lsupap}, there is $\gamma$ such that ${\rm lits}(\gamma) \subseteq \tau$ and
      $[\alpha]_\Lambda \leq [\gamma]_\Lambda \leq [\beta]_\Lambda$, i.e., $\gamma$ is a Lyndon
      interpolant for $\alpha \to \beta$ in $\Lambda$.
    \end{proof}
    \begin{lemma}
      \label{l:supap-inj} Consider a span $\mathfrak{A}_1 \overset{f_1}{\hookleftarrow}
      \mathfrak{L}_0 \overset{f_2}{\hookrightarrow} \mathfrak{A}_2$. If $\mathfrak{A}$ with
      homomorphisms $g_k : \mathfrak{A}_k \to \mathfrak{A}$ satisfies \cref{eq:lsupap}, then $g_1$
      and $g_2$ are embeddings.
    \end{lemma}
    \begin{proof}
      Suppose that $g_1(a_1) = \bot = g_2(\bot)$. Then, by \cref{eq:lsupap}, there is $a_0 \in L_0$
      such that $a_1 \leq f_1(a_0)$ and $f_2(a_0) \leq \bot$. Since $f_2$ is injective,
      $a_0 = \bot$, whence $a_1 = \bot$. For $g_2$, the argument is similar.
    \end{proof}
    \begin{theorem}
      \label{crit:alg} A normal logic $\Lambda$ has LIP iff $\mathrm{Alg}(\Lambda)$ has LSupAP.
    \end{theorem}
    \begin{proof}
      By \cref{suff:alg}, the backward implication holds for every monotone logic. Let us show that
      the forward implication is true for normal $\Lambda$.

      Let $\Lambda$ be a normal logic with LIP. Consider a span
      $\mathfrak{A}_1 \hookleftarrow \mathfrak{L}_0 \hookrightarrow \mathfrak{A}_2$ between
      $\Lambda$-algebras. Without loss of generality, we assume that $\mathfrak{L}_0$ is a common
      sublattice of $\mathfrak{A}_1$ and $\mathfrak{A}_2$ and embeddings are identical. Fix pairwise
      distinct variables $p^k_a$ for $a \in A_k$. Let $\nu_k := \{ p^k_a \mid a \in A_k \}$,
      $\vartheta_k : \nu_k \to A_k$ be the valuation on $\mathfrak{A}_k$ defined as follows:
      $\vartheta_k(p^k_a) := a$. Put $\mathfrak{M}_k := (\mathfrak{A}_k, \vartheta_k)$. Denote by
      $\Sigma$ the closure of the set
      \begin{gather*}
        \Lambda \cup \Th \mathfrak{M}_1 \cup \Th \mathfrak{M}_2 \cup \{ \Box^l(p^1_c \to p^2_c) \mid
        l \in \omega, c \in L_0 \}.
      \end{gather*}
      under modus ponens. It is easy to see that $\Sigma$ is closed under the necessitation rule
      (i.e., $\Box\varphi \in \Sigma$ whenever $\varphi \in \Sigma$), whence it is closed under the
      rule of equivalent replacement. Consider the Lindenbaum-Tarski algebra $\mathfrak{A}_\Sigma$.
      Clearly, $\mathfrak{A}_\Sigma \vDash \Lambda$ and the mappings $g_k(a) := [p^k_a]_\Sigma$ are
      homomorphisms from $\mathfrak{A}_k$ to $\mathfrak{A}_\Sigma$. Moreover, for $c \in L_0$,
      $g_1(c) = [p^1_c]_\Sigma \leq [p^2_c]_\Sigma = g_2(c)$.

      Let us show that $\mathfrak{A}_\Sigma, g_1, g_2$ satisfies \cref{eq:lsupap}. Suppose that
      $g_1(a_1) \leq g_2(a_2)$ for $a_k \in A_k$. Then $\Sigma \vdash p^1_{a_1} \to p^2_{a_2}$. By
      the deduction theorem, there are $\varphi^1 \in \Th \mathfrak{M}_1$,
      $\varphi^2 \in \Th \mathfrak{M}_2$, $l_1, \dots, l_n \in \omega$, and
      $c_1, \dots, c_n \in L_0$ such that
      \begin{gather*}
        \Lambda \vdash \varphi^1 \wedge \varphi^2 \wedge \bigwedge_{i=1}^n \Box^{l_i}(p^1_{c_i} \to
        p^2_{c_i}) \to (p^1_{a_1} \to p^2_{a_2}).
      \end{gather*}

      Then $\Lambda \vdash \xi \to \zeta$, where $\xi := \varphi^1 \wedge p^1_{a_1}$ and
      \begin{gather*}
        \zeta := \varphi^2 \wedge \bigwedge_{i=1}^n \Box^{l_i}(p^1_{c_i} \to p^2_{c_i}) \to
        p^2_{a_2}.
      \end{gather*}
      Observe that ${\rm lits}(\xi) \subseteq \nu_1^\pm$ and
      ${\rm lits}(\zeta) \cap \nu_1^\pm \subseteq \tau$ for
      $\tau := \{ p^1_{c_1}, \dots, p^1_{c_n} \}$. By LIP,
      $\Lambda \vdash (\varphi^1 \wedge p^1_{a_1} \to \gamma) \wedge (\gamma \to \zeta)$ for some
      positive formula $\gamma(p^1_{c_1}, \dots, p^1_{c_n})$. Let us substitute $p^2_{c_i}$ for
      $p^1_{c_i}$ in the second implication. Then implications $p^1_{c_i} \to p^2_{c_i}$ in $\zeta$
      become tautologies and we obtain $\Lambda \vdash \gamma' \to (\varphi^2 \to p^2_{a_2})$, where
      $\gamma' = \gamma(p^2_{c_1}, \dots, p^2_{c_n})$.

      Let $a_0 := \vartheta_1(\gamma) = \vartheta_2(\gamma')$. Since $\gamma$ is positive and
      $c_1, \dots, c_n \in L_0$, $a_0 \in L_0$. Since $\mathfrak{A}_1$ and $\mathfrak{A}_2$ are
      $\Lambda$-algebras, we have
      \begin{gather*}
        a_1 = \vartheta_1(\varphi^1 \wedge p^1_{a_1}) \leq \vartheta_1(\gamma) = a_0 =
        \vartheta_2(\gamma') \leq \vartheta_2(\varphi^2 \to p^2_{a_2}) = a_2,
      \end{gather*}
      i.e., \cref{eq:lsupap} holds. By \cref{l:supap-inj}, $g_1$ and $g_2$ are embeddings. Thus
      $\mathfrak{A}_\Sigma, g_1, g_2$ is a superamalgam of the span
      $\mathfrak{A}_1 \hookleftarrow \mathfrak{L}_0 \hookrightarrow \mathfrak{A}_2$.
    \end{proof}
  \subsection{Relational formulation}
    \begin{definition}
      A relation $S \subseteq A_1 \times A_2$ is a \emph{subordination} between monotone modal
      algebras $\mathfrak{A}_1$ and $\mathfrak{A}_2$ (notation
      $S : \mathfrak{A}_1 \lesssim \mathfrak{A}_2$) if it is a modal sublattice of
      $\mathfrak{A}_1 \times \mathfrak{A}_2$, satisfying the following condition:
      \begin{gather}
        a_1 \leq b_1 \mathrel S b_2 \leq a_2 \Rightarrow a_1 \mathrel S a_2. \label{eq:subord-mon}
      \end{gather}
      Subordination $S : \mathfrak{A}_1 \lesssim \mathfrak{A}_2$ is \emph{full} if
      $a_1 \mathrel S \bot \Rightarrow a_1 = \bot$ and $\top \mathrel S a_2 \Rightarrow a_2 = \top$.
    \end{definition}
    \begin{definition}
      An algebra $\mathfrak{A}$ with homomorphisms $g_k : \mathfrak{A}_k \to \mathfrak{A}$ is an
      \emph{amalgam} of a subordination $S : \mathfrak{A}_1 \lesssim \mathfrak{A}_2$ if, for all
      $a_1 \in A_1$ and $a_2 \in A_2$,
      \begin{gather}
        g_1(a_1) \leq g_2(a_2) \Leftrightarrow a_1 \mathrel S a_2. \label{eq:subord-am}
      \end{gather}
      We say that a class of algebras $\mathfrak{C}$ has the \emph{subordination amalgamation
      property (SubordAP)} if every full subordination between algebras from $\mathfrak{C}$ has an
      amalgam in $\mathfrak{C}$.
    \end{definition}
    If $\mathfrak{A}, g_1, g_2$ is an amalgam of a full subordination
    $S : \mathfrak{A}_1 \lesssim \mathfrak{A}_2$, then
    \begin{gather*}
      g_1(a_1) = \bot = g_2(\bot) \Rightarrow a_1 \mathrel S \bot \Rightarrow a_1 = \bot,
    \end{gather*}
    whence $g_1$ and, similarly, $g_2$ are embeddings.
    \begin{lemma}
      \label{span-to-subord} For a span $\mathfrak{A}_1 \overset{f_1}{\hookleftarrow} \mathfrak{L}_0
      \overset{f_2}{\hookrightarrow} \mathfrak{A}_2$ between monotone algebras, the relation
      \begin{gather*}
        a_1 \mathrel S a_2 :\Leftrightarrow \E{ a_0 \in L_0}(a_1 \leq f_1(a_0) \text{ and }f_2(a_0)
        \leq a_2)
      \end{gather*}
      is a full subordination. Moreover, every amalgam $\mathfrak{A}, g_1, g_2$ of $S$ is a
      superamalgam of the initial span.
    \end{lemma}
    \begin{proof}
      $S$ clearly satisfies~\cref{eq:subord-mon}. It is straightforward to check that $S$ is a modal
      sublattice of $\mathfrak{A}_1 \times \mathfrak{A}_2$. E.g., if $a_1 \leq f_1(a_0)$ and
      $f_2(a_0) \leq a_2$, then, by monotonicity, $\Box a_1 \leq \Box f_1(a_0) = f_1(\Box a_0)$ and
      $f_2(\Box a_0) = \Box f_2(a_0) \leq \Box a_2$. If $a_1 \leq f_1(a_0)$ and
      $f_2(a_0) \leq \bot$, then, since $f_2$ is injective, $a_0 = \bot$, hence $a_1 = \bot$. So,
      $a_1 \mathrel S \bot \Rightarrow a_1 = \bot$. Similarly, since $f_1$ is injective,
      $\top \mathrel S a_2 \Rightarrow a_2 = \top$.

      Now, let $\mathfrak{A}, g_1, g_2$ be an amalgam of $S$. By~\cref{eq:subord-am}, we have
      \begin{gather*}
        g_1(a_1) \leq g_2(a_2) \Leftrightarrow \E{ a_0 \in L_0}(a_1 \leq f_1(a_0) \text{ and
        }f_2(a_0) \leq a_2).
      \end{gather*}
      Thus, \cref{eq:lsupap} holds and, for $a_0 \in L_0$, $g_1f_1(a_0) \leq g_2f_2(a_0)$.
    \end{proof}
    \begin{corollary}
      \label{SubordAP-to-LSupAP} If a class $\mathfrak{C}$ of monotone modal algebras has SubordAP,
      then it has LSupAP.
    \end{corollary}
    By \cref{suff:alg}, we have
    \begin{corollary}
      \label{suff:subord} Let $\Lambda$ be a monotone logic. If every full subordination between
      finitely generated $\Lambda$-algebras has an amalgam in $\mathrm{Alg}(\Lambda)$ (in
      particular, if $\mathrm{Alg}(\Lambda)$ has SubordAP), then $\Lambda$ has LIP.
    \end{corollary}
    \begin{lemma}
      \label{l:crit-subord} Let $\mathfrak{C}$ be a class of normal algebras closed under
      homomorphic images and direct products. If $\mathfrak{C}$ has LSupAP, then every subordination
      between algebras from $\mathfrak{C}$ has an amalgam in $\mathfrak{C}$.
    \end{lemma}
    \begin{proof}
      Consider a subordination $S : \mathfrak{A}_1 \lesssim \mathfrak{A}_2$ between algebras from
      $\mathfrak{C}$. Then we have the span
      \begin{gather*}
        \mathfrak{A}_1 \times \mathfrak{A}_2 \hookleftarrow (\mathfrak{A}_1 \times
        \mathfrak{A}_2)|_S \hookrightarrow \mathfrak{A}_1 \times \mathfrak{A}_2
      \end{gather*}
      with the inclusion maps. By LSupAP, there is a superamalgam $\mathfrak{B}, h_1, h_2$ of this
      span with $\mathfrak{B} \in \mathfrak{C}$. Let $\nabla$ be the principal filter in
      $\mathfrak{B}$ generated by $x := h_1(\top, \bot) \wedge h_2(\bot, \top)$. Since
      $\Box x = h_1(\top, \Box\bot) \wedge h_2(\Box\bot, \top) \geq x$, $\nabla$ is normal. Let
      $\mathfrak{A} := \mathfrak{B}/\nabla$, $\rho$ be the canonical epimorphism
      $\mathfrak{B} \twoheadrightarrow \mathfrak{A}$,
      $\pi_k : \mathfrak{A}_1 \times \mathfrak{A}_2 \twoheadrightarrow \mathfrak{A}_k$ be the
      coordinate projections. If $\pi_1(\vec a) = \top$, then $\vec a \geq (\top, \bot)$, whence
      $\rho h_1(\vec a) = \top$. Therefore, there is a homomorphism
      $g_1 : \mathfrak{A}_1 \to \mathfrak{A}$ such that $g_1\pi_1 = \rho h_1$. Similarly, there is
      $g_2 : \mathfrak{A}_2 \to \mathfrak{A}$ such that $g_2\pi_2 = \rho h_2$, as shown in the
      following diagram:
      
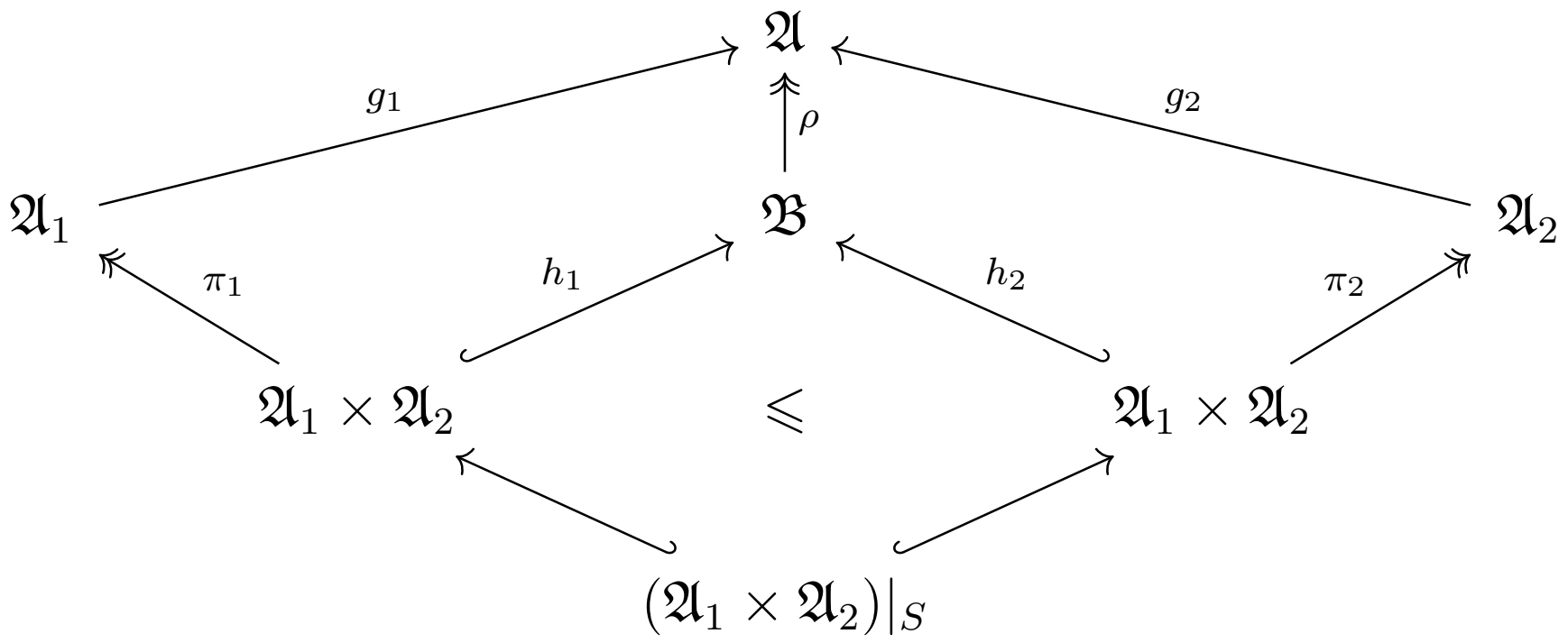
\begin{gather*}
        \begin{tikzcd}
  & & \mathfrak{A} & & \\
  \mathfrak{A}_1
    \arrow[urr, "g_1"]
  & & \mathfrak{B}
    \arrow[u, two heads, "\rho"']
  & & \mathfrak{A}_2
    \arrow[ull, "g_2"'] \\
  & \mathfrak{A}_1 \times \mathfrak{A}_2
      \arrow[ul, two heads, "\pi_1"']
      \arrow[ur, hook, "h_1"]
  & \leqslant
  & \mathfrak{A}_1 \times \mathfrak{A}_2
      \arrow[ul, hook', "h_2"']
      \arrow[ur, two heads, "\pi_2"]
  & \\
  & & (\mathfrak{A}_1 \times \mathfrak{A}_2)|_S
      \arrow[ul, hook']
      \arrow[ur, hook]
  & &
\end{tikzcd}

      \end{gather*}
      For $a_k \in A_k$, we have
      \begin{align*}
        g_1(a_1) \leq g_2(a_2)
        &\Leftrightarrow x \leq \neg h_1(a_1, \bot) \vee h_2(\bot, a_2)\\
        &\Leftrightarrow x \wedge h_1(a_1, \bot) \leq h_2(\bot, a_2)\\
        &\Leftrightarrow h_2(\bot, \top) \wedge h_1(a_1, \bot) \leq h_2(\bot, a_2)\\
        &\Leftrightarrow h_1(a_1, \bot) \leq h_2(\top, a_2).
      \end{align*}
      Let us show that the last condition is equivalent to $a_1 \mathrel S a_2$. Indeed, if
      $h_1(a_1, \bot) \leq h_2(\top, a_2)$, then, by \cref{eq:lsupap}, there is $(b_1, b_2) \in S$
      such that $a_1 \leq b_1$ and $b_2 \leq a_2$, hence, by \cref{eq:subord-mon},
      $a_1 \mathrel S a_2$. Conversely, if $a_1 \mathrel S a_2$, then
      \begin{gather*}
        h_1(a_1, \bot) \leq h_1(a_1, a_2) \leq h_2(a_1, a_2) \leq h_2(\top, a_2).
      \end{gather*}
      Thus, $\mathfrak{A}, g_1, g_2$ is an amalgam of $S$.
    \end{proof}
    \begin{corollary}
      \label{crit:subord} A normal logic $\Lambda$ has LIP iff $\mathrm{Alg}(\Lambda)$ has SubordAP.
    \end{corollary}
 \section{Dual characterization via frames}
  \label{s:frames}
  \subsection{Preliminaries}
    We briefly recall Stone duality and its extensions to normal modal algebras (J\'onsson-Tarski
    duality) and monotone modal algebras (Hansen's $\sigma$ and $\pi$ duality). For more details,
    see \cite{ChZa97} and \cite{Han03}.

    \subsubsection{Stone duality and its generalizations}
      For a topological space\footnote{We allow empty topological spaces and, consequently, empty
      frames.} $\mathfrak{X}$, we denote by $\mathcal{C}(\mathfrak{X})$,
      $\mathcal{O}(\mathfrak{X})$, and $\mathcal{D}(\mathfrak{X})$ the collections of all closed,
      open, and \emph{clopen} (i.e., closed and open) subsets of $\mathfrak{X}$ respectively. We
      also denote by $\mathfrak{X}^*$ the Boolean algebra
      $(\mathcal{D}(\mathfrak{X}), \emptyset, X, \cup, \cap, {-})$, where ${-}U := X \setminus U$.
      Conversely, for a Boolean algebra $\mathfrak{A}^\circ$, we denote by
      $\mathcal{U}(\mathfrak{A}^\circ)$ the collection of all ultrafilters on $\mathfrak{A}^\circ$
      and by $\mathfrak{A}^\circ_*$ the topological space with the carrier
      $\mathcal{U}(\mathfrak{A}^\circ)$ and the clopen basis
      $\{\llbracket a\rrbracket \mid a \in A\}$, where
      $\llbracket a\rrbracket := \{u \in \mathcal{U}(\mathfrak{A}^\circ) \mid a \in u\}$.
      $(\cdot)_*$ and $(\cdot)^*$ form Stone duality between the categories of Boolean algebras with
      homomorphisms and \emph{Stone} (i.e., Hausdorff, compact, and zero-dimensional) topological
      spaces with continuous maps.

      We identify each relation $Z \subseteq X \times Y$ with its image operator
      $Z : \mathcal{P}(X) \to \mathcal{P}(Y)$. The inverse relation $Z^{-1}$ then acts as the
      preimage operator, not necessarily as the inverse of the image operator. In accordance with
      this convention, we write composition of relations in functional order: $Z_2Z_1$ relates $x$
      to $z$ iff $x \mathrel Z_1 y \mathrel Z_2 z$ for some $y$.

      A \emph{general frame} $\mathcal{G}$ is a pair $(\mathfrak{X}, R)$, where $\mathfrak{X}$ is a
      zero-dimensional space and $R$ is a relation on $X$ such that $\mathcal{D}(\mathfrak{X})$ is
      closed under the operator $R^{-1}$. We put $\Box_R := {-}R^{-1}{-}$ and denote by
      $\mathcal{G}^*$ the dual normal modal algebra $(\mathfrak{X}^*, \Box_R)$. Conversely, for a
      normal modal algebra $\mathfrak{A} = (\mathfrak{A}^\circ, \Box)$, we denote by
      $\mathfrak{A}_*$ the general frame $(\mathfrak{A}^\circ_*, R_\Box)$, where
      $u \mathrel R_\Box v :\Leftrightarrow \Box^- u \subseteq v$,
      $\Box^- u := \{a \mid \Box a \in u\}$. A general frame $\mathcal{G} = (\mathfrak{X}, R)$ is
      \emph{descriptive} if $\mathfrak{X}$ is Stone and $R\{w\}$ is closed for all $w \in X$. A
      mapping $f : X_1 \to X_2$ is a \emph{morphism} between general frames
      $\mathcal{G}_k = (\mathfrak{X}_k, R_k)$ (notation $f : \mathcal{G}_1 \to \mathcal{G}_2$) if
      $f^{-1}D \in \mathcal{D}(\mathfrak{X}_1)$ and $f^{-1}R_2^{-1}D = R_1^{-1}f^{-1}D$ for all
      $D \in \mathcal{D}(\mathfrak{X}_2)$. Then
      $f^{-1}|_{\mathcal{D}(\mathfrak{X}_2)} : \mathcal{G}_2^* \to \mathcal{G}_1^*$ is a
      homomorphism of modal algebras. For Kripke frames, these are precisely p-morphisms (also known
      as bounded morphisms). For descriptive frames, morphisms are precisely continuous p-morphisms.
      $\mathfrak{A} \mapsto \mathfrak{A}_*$ and $\mathcal{G} \mapsto \mathcal{G}^*$ form
      J\'onsson-Tarski duality between the categories of normal modal algebras with homomorphisms
      and descriptive frames with morphisms.

      A \emph{general monotone neighborhood frame} $\mathfrak{G}$ is a pair $(\mathfrak{X}, \Box)$,
      where $\mathfrak{X}$ is a zero-dimensional space and $\Box$ is a monotone operator on
      $\mathcal{P}(X)$ such that $\mathcal{D}(\mathfrak{X})$ is closed under $\Box$. Denote by
      $\mathfrak{G}^*$ the dual modal algebra $(\mathfrak{X}^*, \Box)$. For a general frame
      $\mathcal{G} = (\mathfrak{X}, R)$, we put $\mathfrak{n}\mathcal{G} := (\mathfrak{X}, \Box_R)$.
      Since $\mathcal{G}^* = (\mathfrak{n}\mathcal{G})^*$, we can consider general frames as special
      cases of general neighborhood frames. Conversely, if
      $\mathfrak{A} = (\mathfrak{A}^\circ, \Box)$ is a monotone modal algebra, then
      $\Box : \llbracket a\rrbracket \mapsto \llbracket\Box a\rrbracket$ is a monotone operator on
      $\mathcal{D}(\mathfrak{X})$, where $\mathfrak{X} := \mathfrak{A}^\circ_*$. We consider two
      extensions of $\Box$ to $\mathcal{P}(X)$ called \emph{$\sigma$-} and \emph{$\pi$-extensions}:
      \begin{gather*}
        \Box^\sigma V := \bigcup_{\mathcal{C}(\mathfrak{X}) \ni C \subseteq
        V}\,\bigcap_{\mathcal{D}(\mathfrak{X}) \ni D \supseteq C} \Box D,\\
        \Box^\pi V := \bigcap_{\mathcal{O}(\mathfrak{X}) \ni U \supseteq
        V}\,\bigcup_{\mathcal{D}(\mathfrak{X}) \ni D \subseteq U} \Box D.
      \end{gather*}
      It is easy to verify that
      \begin{itemize}
        \item $\Box^\sigma$ and $\Box^\pi$ are monotone extensions of $\Box$;
        \item $\Box^\sigma C = \bigcap_{\mathcal{D}(\mathfrak{X}) \ni D \supseteq C} \Box D$ and
              $\Box^\pi U = \bigcup_{\mathcal{D}(\mathfrak{X}) \ni D \subseteq U} \Box D$ for
              $C \in \mathcal{C}(\mathfrak{X})$, $U \in \mathcal{O}(\mathfrak{X})$;
        \item ${-}\Box^\sigma{-}$ and ${-}\Box^\pi{-}$ are, respectively, $\pi$- and
              $\sigma$-extensions of the operator
              $\Dmd : \llbracket a\rrbracket \mapsto \llbracket\Dmd a\rrbracket$ (we denote them by
              $\Dmd^\pi$ and $\Dmd^\sigma$ respectively). Note that $\sigma$ and $\pi$ are exchanged
              here.
      \end{itemize}
      We put $\mathfrak{A}_\sigma := (\mathfrak{A}^\circ_*, \Box^\sigma)$ and
      $\mathfrak{A}_\pi := (\mathfrak{A}^\circ_*, \Box^\pi)$. A general neighborhood frame
      $\mathfrak{G} = (\mathfrak{X}, \Box)$ is \emph{$\sigma$-descriptive}
      (\emph{$\pi$-descriptive}) if $\mathfrak{X}$ is Stone and $\Box$ is a
      $\sigma$\nobreakdash-extension ($\pi$-extension) of its restriction to
      $\mathcal{D}(\mathfrak{X})$. A mapping $f : X_1 \to X_2$ is a \emph{morphism} between general
      neighborhood frames $\mathfrak{G}_k = (\mathfrak{X}_k, \Box_k)$ (notation
      $f : \mathfrak{G}_1 \to \mathfrak{G}_2$) if $f^{-1}D \in \mathcal{D}(\mathfrak{X}_1)$ and
      $f^{-1}\Box_2D = \Box_1f^{-1}D$ for all $D \in \mathcal{D}(\mathfrak{X}_2)$. Then
      $\mathfrak{A} \mapsto \mathfrak{A}_\sigma$, $\mathfrak{G} \mapsto \mathfrak{G}^*$ and
      $\mathfrak{A} \mapsto \mathfrak{A}_\pi$, $\mathfrak{G} \mapsto \mathfrak{G}^*$ form dualities
      between the categories of monotone modal algebras with homomorphisms and $\sigma$- and
      $\pi$-descriptive frames with morphisms. If $\mathfrak{A}$ is normal, then
      $\mathfrak{A}_\sigma = \mathfrak{A}_\pi = \mathfrak{n}(\mathfrak{A}_*)$.
    \subsubsection{Canonicity}
      A \emph{Kripke frame} is a pair $\mathcal{F} = (X, R)$, where $R$ is a relation on $X$. For a
      general frame $\mathcal{G} = (\mathfrak{X}, R)$, $(X, R)$ is its \emph{underlying} Kripke
      frame. We also consider Kripke frames as general frames with discrete topology. All semantic
      notions (valuations, truth, validity) are transferred to general (and, in particular, Kripke)
      frames from their dual modal algebras. For a normal logic $\Lambda$, the classes of all its
      descriptive and Kripke frames are denoted by $\mathrm{DFr}(\Lambda)$ and
      $\mathrm{KFr}(\Lambda)$ respectively. A general frame $\mathcal{G}$ is \emph{finitely
      (countably) generated} if such is its dual algebra $\mathcal{G}^*$. A normal modal logic
      $\Lambda$ is \emph{(finitely/countably) canonical} if it is valid in the underlying frames of
      all its (finitely/countably generated) descriptive frames. A formula $\varphi$ is
      \emph{canonical} if $\mathrm{K} + \{\varphi\}$ is canonical. Clearly, if all formulas in
      $\Gamma$ are canonical, then $\mathrm{K} + \Gamma$ is canonical. Notice that the usage of the
      terms here is not quite standard: countably canonical and canonical logics according to our
      definitions correspond, respectively, to canonical and d-persistent ones in \cite{ChZa97}.

      A \emph{monotone neighborhood frame} is a pair $\mathfrak{F} = (X, \Box)$, where $\Box$ is a
      monotone operator on $\mathcal{P}(X)$. As in the case of Kripke frames, we define an
      underlying neighborhood frame of a general neighborhood frame, consider neighborhood frames as
      general frames with discrete topology, and transfer all semantic notions to neighborhood
      frames from their dual modal algebras. For a monotone logic $\Lambda$, the classes of all its
      neighborhood, general neighborhood, and $\sigma$-/$\pi$-descriptive frames are denoted by
      $\mathrm{NFr}(\Lambda)$, $\mathrm{GFr}(\Lambda)$, $\sigma$-/$\pi$-$\mathrm{DFr}(\Lambda)$
      respectively. A general neighborhood frame $\mathfrak{G}$ is \emph{finitely generated} if such
      is $\mathfrak{G}^*$. A monotone modal logic $\Lambda$ is \emph{(finitely) $\sigma$-canonical}
      if it is valid in the underlying frames of all its (finitely generated) $\sigma$-descriptive
      frames. A formula $\varphi$ is \emph{$\sigma$-canonical} if $\mathrm{EM} + \{\varphi\}$ is
      $\sigma$-canonical. If all formulas in $\Gamma$ are $\sigma$-canonical, then
      $\mathrm{EM} + \Gamma$ is $\sigma$-canonical. \emph{$\pi$-canonicity} is defined similarly.
      Hansen proved $\sigma$- and $\pi$-canonicity for a broad class of formulas:
      \begin{theorem}[{\cite[Theorems 10.34 and 10.44]{Han03}}]
        \label{han-can} Formulas of the form
        \begin{gather*}
          \alpha(\vec p) \to \bigvee_{i<n}\#p_{r_i} \vee \bigvee_{j<m}p_{s_j},
        \end{gather*}
        where $\alpha(\vec p)$ is positive and $\# = \Dmd$ ($\# = \Box$), are $\sigma$-canonical
        ($\pi$-canonical).
      \end{theorem}
      Since $\mathfrak{A}_\sigma = \mathfrak{A}_\pi = \mathfrak{n}(\mathfrak{A}_*)$ for normal
      $\mathfrak{A}$, a normal modal logic is (finitely) $\sigma$- or $\pi$-canonical iff it is
      (finitely) canonical.
    \subsubsection{\texorpdfstring{$\Diamond\Box$}{<>[]}-duality}
      The symmetry between $\sigma$-notions and $\pi$-notions described above is not accidental. For
      a formula $\varphi$, consider its dual $\varphi^d$ which is obtained from $\varphi$ by
      replacing $\Box$ by $\Dmd$ and vice versa. Then $\Lambda$ is a monotone logic iff such is the
      set $\Lambda^d := \{\varphi^d \mid \varphi \in \Lambda\}$. For a general neighborhood frame
      $\mathfrak{G} = (\mathfrak{X}, \Box)$, we put $\mathfrak{G}^d := (\mathfrak{X}, \Dmd)$.
      Clearly, $\mathfrak{G}$ is $\sigma$-descriptive iff $\mathfrak{G}^d$ is $\pi$-descriptive and
      vice versa, $\mathfrak{G} \vDash \varphi$ iff $\mathfrak{G}^d \vDash \varphi^d$. Thus,
      $\Lambda$ is $\sigma$-canonical iff $\Lambda^d$ is $\pi$-canonical. To distinguish it from
      Stone duality and its generalizations, we will refer to this duality as
      \emph{$\Dmd\Box$-duality}.
  \subsection{Duality between subordinations and bisimulations}
    It is known~\cite{BBSV17,ABC23} that by Stone duality \emph{subordinations} between Boolean
    algebras (i.e., bounded sublattices
    $S \subseteq \mathfrak{A}^\circ_1 \times \mathfrak{A}^\circ_2$ satisfying \cref{eq:subord-mon})
    correspond to \emph{closed relations} between Stone spaces (i.e.,
    $Z \subseteq \mathfrak{X}_1 \times \mathfrak{X}_2$ closed in the product topology). Here, we
    state this result in a slightly more general form and then extend it to the modal case.

    A relation $Z \subseteq X_1 \times X_2$ between topological spaces is called \emph{full} if
    ${\rm dom\,} Z = X_1$ and ${\rm rng\,} Z = X_2$.
    \begin{proposition}
      \label{bool-dual} For each relation $Z$ between zero-dimensional spaces $\mathfrak{X}_1$ and
      $\mathfrak{X}_2$, the relation
      $Z^* \subseteq \mathcal{D}(\mathfrak{X}_1) \times \mathcal{D}(\mathfrak{X}_2)$ defined by
      \begin{gather*}
        D_1 \mathrel Z^* D_2 :\Leftrightarrow Z D_1 \subseteq D_2
      \end{gather*}
      is a subordination between $\mathfrak{X}_1^*$ and $\mathfrak{X}_2^*$. If $Z$ is full, then
      $Z^*$ is a full subordination.

      For each subordination $S$ between Boolean algebras $\mathfrak{A}^\circ_1$ and
      $\mathfrak{A}^\circ_2$, the relation
      $S_* \subseteq \mathcal{U}(\mathfrak{A}^\circ_1) \times \mathcal{U}(\mathfrak{A}^\circ_2)$
      defined by
      \begin{gather*}
        u_1 \mathrel S_* u_2 :\Leftrightarrow Su_1 \subseteq u_2
      \end{gather*}
      is closed in $(\mathfrak{A}^\circ_1)_* \times (\mathfrak{A}^\circ_2)_*$ and $(S_*)^*$ equals
      $S$ up to the natural isomorphism $((\mathfrak{A}^\circ_1)_*)^* \times
      ((\mathfrak{A}^\circ_2)_*)^* \cong \mathfrak{A}^\circ_1 \times \mathfrak{A}^\circ_2$. If $S$
      is a full subordination, then $S_*$ is full.

      Moreover, for each $Z$ the relation $(Z^*)_*$ is the closure of $\iota_2Z\iota_1^{-1}$, where
      $\iota_k : \mathfrak{X}_k \to (\mathfrak{X}_k^*)_*$ are the natural maps of the
      zero-dimensional spaces into their second duals.
    \end{proposition}
    \begin{proof}
      Notice that, if $ZD_1 \subseteq D_2$ and $Z\mathrm{E}_1 \subseteq \mathrm{E}_2$, then
      \begin{gather*}
        Z(D_1 \cap \mathrm{E}_1) \subseteq ZD_1 \cap Z\mathrm{E}_1 \subseteq D_2 \cap
        \mathrm{E}_2,\\
        Z(D_1 \cup \mathrm{E}_1) = ZD_1 \cup Z\mathrm{E}_1 \subseteq D_2 \cup \mathrm{E}_2.
      \end{gather*}
      Therefore $Z^*$ is a sublattice of $\mathfrak{X}_1^* \times \mathfrak{X}_2^*$. Clearly, it
      contains the bounds and satisfies \cref{eq:subord-mon}. If $Z$ is full, then
      $ZD_1 = \emptyset \Rightarrow D_1 = \emptyset$ and $ZX_1 \subseteq D_2 \Rightarrow D_2 = X_2$,
      hence $Z^*$ is full.

      For the second claim, notice that
      \begin{gather}
        S_* = \bigcap_{(a_1, a_2) \in S}\bigl(\mathcal{U}(\mathfrak{A}^\circ_1) \times
        \mathcal{U}(\mathfrak{A}^\circ_2)\bigr) \setminus \bigl(\llbracket a_1\rrbracket \times
        \llbracket\neg a_2\rrbracket\bigr). \label{eq:188}
      \end{gather}
      Hence, $S_*$ is closed. It is also easy to verify that, for each $B_k \subseteq A_k$, $SB_1$
      is upward-closed and $S^{-1}B_2$ is downward-closed. Moreover, if $B_1$ is a filter and $B_2$
      is an ideal, then $SB_1$ is a filter and $S^{-1}B_2$ is an ideal.

      Now, let us show that $a_1 \mathrel S a_2 \Leftrightarrow S_*\llbracket a_1\rrbracket
      \subseteq \llbracket a_2\rrbracket$. The left-to-right implication is clear. Conversely, if
      $(a_1, a_2) \notin S$, then there is an ultrafilter
      $u_1 \in \mathcal{U}(\mathfrak{A}^\circ_1)$ containing $a_1$ and disjoint from the ideal
      $S^{-1}\{a_2\}$. Since $a_2 \notin S u_1$, there is an ultrafilter
      $u_2 \in \mathcal{U}(\mathfrak{A}^\circ_2)$ containing $S u_1$ but not $a_2$. Thus,
      $u_1 \mathrel S_* u_2$, whereas $u_1 \in \llbracket a_1\rrbracket$ and
      $u_2 \notin \llbracket a_2\rrbracket$.

      If $S$ is full, then, for $u_1 \in \mathcal{U}(\mathfrak{A}^\circ_1)$, $S u_1$ is a proper
      filter in $\mathfrak{A}^\circ_2$. Hence, there is an ultrafilter
      $u_2 \in \mathcal{U}(\mathfrak{A}^\circ_2)$ extending $S u_1$. Similarly, for
      $u_2' \in \mathcal{U}(\mathfrak{A}^\circ_2)$, $S^{-1}(A_2 \setminus u_2')$ is a proper ideal,
      hence there is an ultrafilter $u_1' \in \mathcal{U}(\mathfrak{A}^\circ_1)$ disjoint from it.
      Clearly, $S u_1' \subseteq u_2'$. Thus, $S_*$ is full.

      Finally, by \cref{eq:188},
      \begin{gather*}
        (Z^*)_* = \bigcap_{(D_1, -D_2) \in Z^*}\bigl(\mathcal{U}(\mathfrak{X}_1^*) \times
        \mathcal{U}(\mathfrak{X}_2^*)\bigr) \setminus \bigl(\llbracket D_1\rrbracket \times
        \llbracket D_2\rrbracket\bigr).
      \end{gather*}
      Since $x_k \in D_k \Leftrightarrow \iota_k(x_k) \in \llbracket D_k\rrbracket$, putting
      $Z' := \iota_2Z\iota_1^{-1}$,
      \begin{gather*}
        ZD_1 \subseteq {-}D_2 \Leftrightarrow (D_1 \times D_2) \cap Z = \emptyset \Leftrightarrow
        (\llbracket D_1\rrbracket \times \llbracket D_2\rrbracket) \cap Z' = \emptyset
      \end{gather*}
      Thus, $(Z^*)_*$ is the intersection of complements of basic clopen sets disjoint from $Z'$,
      i.e., it is the closure of $Z'$.
    \end{proof}
    A relation $Z \subseteq X_1 \times X_2$ is called a \emph{bisimulation} between general
    neighborhood frames $\mathfrak{G}_k = (\mathfrak{X}_k, \Box_k)$ (notation
    $Z : \mathfrak{G}_1 \simeq \mathfrak{G}_2$) if $Z$ is closed in
    $\mathfrak{X}_1 \times \mathfrak{X}_2$ and satisfies
    \begin{itemize}
      \item (zig): $Z \Dmd_1 V_1 \subseteq \Dmd_2 Z V_1$ for all $V_1 \subseteq X_1$,
      \item (zag): $Z \Box_1 V_1 \subseteq \Box_2 Z V_1$ for all $V_1 \subseteq X_1$.
    \end{itemize}
    Note that, for every relation $Z \subseteq X_1 \times X_2$, the operators $Z$ and
    $Z^\sharp := -Z^{-1}-$ form a monotone Galois connection between $\mathcal{P}(X_1)$ and
    $\mathcal{P}(X_2)$:
    \begin{align*}
      Z V_1 \subseteq V_2
      &\Leftrightarrow Z V_1 \cap (-V_2) = \emptyset\\
      &\Leftrightarrow V_1 \cap Z^{-1}(-V_2) = \emptyset\\
      &\Leftrightarrow V_1 \subseteq Z^\sharp V_2.
    \end{align*}
    In particular, $Z^\sharp Z \geq 1_{X_1}$ and $ZZ^\sharp \leq 1_{X_2}$.
    \begin{lemma}
      For any relation $Z \subseteq X_1 \times X_2$, (zag) is equivalent to
      \begin{itemize}
        \item (zag$\,'$): $Z^{-1} \Dmd_2 V_2 \subseteq \Dmd_1 Z^{-1} V_2$ for all
              $V_2 \subseteq X_2$.
      \end{itemize}
      In particular, $Z : \mathfrak{G}_1 \simeq \mathfrak{G}_2$ iff
      $Z^{-1} : \mathfrak{G}_2 \simeq \mathfrak{G}_1$.
    \end{lemma}
    \begin{proof}
      Note that (zag$'$) can be written as
      \begin{align*}
        Z^{-1} \Dmd_2 \leq \Dmd_1 Z^{-1} &\Leftrightarrow \Box_1{-}Z^{-1} \leq
        {-}Z^{-1}{-}\Box_2{-}\\
        &\Leftrightarrow \Box_1Z^\sharp \leq Z^\sharp\Box_2.
      \end{align*}
      So, if (zag) holds, then
      \begin{gather*}
        \Box_1 Z^\sharp \leq Z^\sharp Z \Box_1 Z^\sharp \leq Z^\sharp \Box_2 Z Z^\sharp \leq
        Z^\sharp \Box_2.
      \end{gather*}
      The converse is symmetric.
    \end{proof}
    One can check that, for relational general frames $\mathcal{G}_k = (\mathfrak{X}_k, R_k)$, (zig)
    and (zag) are equivalent to the following well-known conditions:
    \begin{itemize}
      \item (zig): $\A{(v_1, v_2) \in Z}\A{ u_1 \in R_1\{v_1\}}\E{ u_2 \in R_2\{v_2\}}(u_1
            \mathrel Z u_2)$;
      \item (zag): $\A{(v_1, v_2) \in Z}\A{ u_2 \in R_2\{v_2\}}\E{ u_1 \in R_1\{v_1\}}(u_1
            \mathrel Z u_2)$.
    \end{itemize}
    \begin{proposition}
      \label{s-to-b} For each bisimulation $Z : \mathfrak{G}_1 \simeq \mathfrak{G}_2$ between
      general neighborhood frames, $Z^*$ is a subordination between modal algebras
      $\mathfrak{G}_1^*$ and $\mathfrak{G}_2^*$.
    \end{proposition}
    \begin{proof}
      By \cref{bool-dual}, $Z^*$ is a bounded sublattice of
      $\mathfrak{G}_1^* \times \mathfrak{G}_2^*$ satisfying~\cref{eq:subord-mon}. Suppose that
      $D_1 \mathrel Z^* D_2$, i.e., $ZD_1 \subseteq D_2$. Then
      $Z\Dmd_1D_1 \subseteq \Dmd_2ZD_1 \subseteq \Dmd_2D_2$, and
      $Z\Box_1D_1 \subseteq \Box_2ZD_1 \subseteq \Box_2D_2$ by (zig) and (zag) respectively. Thus,
      $\Dmd D_1 \mathrel Z^* \Dmd D_2$ and $\Box D_1 \mathrel Z^* \Box D_2$.
    \end{proof}
    \begin{lemma}
      \label{l:Z-closed} If $Z$ is a closed relation between Stone spaces $\mathfrak{X}_1$ and
      $\mathfrak{X}_2$, then $ZC_1 \in \mathcal{C}(\mathfrak{X}_2)$ for
      $C_1 \in \mathcal{C}(\mathfrak{X}_1)$ and $Z^\sharp U_2 \in \mathcal{O}(\mathfrak{X}_1)$ for
      $U_2 \in \mathcal{O}(\mathfrak{X}_2)$.
    \end{lemma}
    \begin{proof}
      Consider projections $\pi_k : X_1 \times X_2 \to X_k$. If $C_1 \subseteq X_1$ is closed, then
      $Z \cap \pi_1^{-1} C_1$ is a closed and, hence, compact subset of
      $\mathfrak{X}_1 \times \mathfrak{X}_2$. Therefore, $Z C_1 = \pi_2 (Z \cap \pi_1^{-1} C_1)$ is
      a closed subset of $\mathfrak{X}_2$. The second claim follows by applying the first to
      $Z^{-1}$ and taking complements.
    \end{proof}
    \begin{lemma}
      \label{l:35} Let $Z$ be a closed relation between Stone spaces $\mathfrak{X}_1$ and
      $\mathfrak{X}_2$. Suppose that $C_1 \in \mathcal{C}(\mathfrak{X}_1)$ and
      $D_2 \in \mathcal{D}(\mathfrak{X}_2)$ are such that $Z C_1 \subseteq D_2$. Then there is
      $D_1 \in \mathcal{D}(\mathfrak{X}_1)$ such that $C_1 \subseteq D_1$ and $Z D_1 \subseteq D_2$.
    \end{lemma}
    \begin{proof}
      Note that $C_1 \subseteq Z^\sharp D_2 \in \mathcal{O}(\mathfrak{X}_1)$. By
      zero-dimensionality, $C_1$ can be covered by clopen subsets of $Z^\sharp D_2$. By compactness,
      finitely many of them suffice. Let $D_1$ be their union. Then $D_1$ is clopen and
      $C_1 \subseteq D_1 \subseteq Z^\sharp D_2$, whence $ZD_1 \subseteq D_2$.
    \end{proof}
    \begin{proposition}
      \label{b-to-s} For each subordination $S : \mathfrak{A}_1 \lesssim \mathfrak{A}_2$ between
      monotone modal algebras, $S_*$ is a bisimulation between $\sigma$-dual general neighborhood
      frames $(\mathfrak{A}_1)_\sigma$ and $(\mathfrak{A}_2)_\sigma$ and between $\pi$-dual ones
      $(\mathfrak{A}_1)_\pi$ and $(\mathfrak{A}_2)_\pi$.
    \end{proposition}
    \begin{proof}
      By $\Dmd\Box$-duality, we may consider only
      $(\mathfrak{A}_k)_\sigma = (\mathfrak{X}_k, \Box_k^\sigma)$. By \cref{bool-dual} $S_*$ is
      closed and $(S_*)^*$ is a subordination. In particular, for clopen $D_k \subseteq X_k$,
      \begin{gather*}
        S_* D_1 \subseteq D_2 \Rightarrow S_* \Box_1^\sigma D_1 \subseteq \Box_2^\sigma D_2.
      \end{gather*}
      Now, let $C_1 \subseteq X_1$ be closed and $D_2 \supseteq S_* C_1$ be clopen. By \cref{l:35},
      there is a clopen set $D_1$ such that $C_1 \subseteq D_1$ and $S_* D_1 \subseteq D_2$. Hence,
      \begin{gather*}
        S_*\Box_1^\sigma C_1 \subseteq S_*\Box_1^\sigma D_1 \subseteq \Box_2^\sigma D_2.
      \end{gather*}
      Since $S_* C_1$ is closed, taking the intersection over all such $D_2$, we obtain
      \begin{gather*}
        S_*\Box_1^\sigma C_1 \subseteq \Box_2^\sigma S_* C_1.
      \end{gather*}
      Therefore, for arbitrary $V_1 \subseteq X_1$,
      \begin{gather*}
        S_*\Box_1^\sigma V_1 = \bigcup_{\mathcal{C}(\mathfrak{X}_1) \ni C_1 \subseteq V_1}
        S_*\Box_1^\sigma C_1
        \subseteq \bigcup_{\mathcal{C}(\mathfrak{X}_1) \ni C_1 \subseteq V_1} \Box_2^\sigma S_* C_1
        \subseteq \Box_2^\sigma S_* V_1.
      \end{gather*}
      Thus, $S_*$ satisfies (zag).

      Now, consider the relation $S^- \subseteq A_2 \times A_1$:
      \begin{gather*}
        a_2 \mathrel S^- a_1 :\Leftrightarrow \neg a_1 \mathrel S \neg a_2.
      \end{gather*}
      It is easy to see that $S^- : \mathfrak{A}_2 \lesssim \mathfrak{A}_1$ and
      $(S_*)^{-1} = (S^-)_*$. It follows that $(S_*)^{-1}$ satisfies (zag), whence $S_*$ satisfies
      (zig).
    \end{proof}
  \subsection{Characterization via general frames}
    \begin{definition}
      Let $Z : \mathfrak{G}_1 \simeq \mathfrak{G}_2$ be a bisimulation between general neighborhood
      frames. We say that a general neighborhood frame $\mathfrak{G}$ with morphisms
      $f_k : \mathfrak{G} \to \mathfrak{G}_k$ is an \emph{amalgam} of $Z$ if $Z = f_2f_1^{-1}$,
      i.e., for $w_1 \in X_1$ and $w_2 \in X_2$,
      \begin{gather}
        w_1 \mathrel Z w_2 \Leftrightarrow \E{ w \in X}(f_1(w) = w_1 \text{ and } f_2(w) =
        w_2).\label{eq:bisim-am}
      \end{gather}
      A class $\mathfrak{D}$ of general neighborhood frames has the \emph{bisimulation amalgamation
      property (BAP)} if, for every full bisimulation between frames from $\mathfrak{D}$, there is
      an amalgam $\mathfrak{G}, f_1, f_2$ with $\mathfrak{G} \in \mathfrak{D}$.
    \end{definition}
    \begin{proposition}
      \label{l:126} Let $Z : \mathfrak{G}_1 \simeq \mathfrak{G}_2$ be a bisimulation between general
      neighborhood frames. Suppose that a general neighborhood frame $\mathfrak{G}$ with morphisms
      $f_k : \mathfrak{G} \to \mathfrak{G}_k$ is an amalgam of $Z$. Then
      $\mathfrak{G}^*, f_1^{-1}, f_2^{-1}$ is an amalgam of
      $Z^* : \mathfrak{G}_1^* \lesssim \mathfrak{G}_2^*$.
    \end{proposition}
    \begin{proof}
      For $D_1 \in \mathcal{D}(\mathfrak{X}_1)$ and $D_2 \in \mathcal{D}(\mathfrak{X}_2)$, we have:
      \begin{align*}
        f_1^{-1}D_1 \subseteq f_2^{-1}D_2
        &\Leftrightarrow f_2f_1^{-1}D_1 \subseteq D_2\\
        &\Leftrightarrow ZD_1 \subseteq D_2
      \end{align*}
      Thus, $f_1^{-1}D_1 \subseteq f_2^{-1}D_2 \Leftrightarrow D_1 \mathrel Z^* D_2$.
    \end{proof}
    \begin{corollary}
      \label{suff:bisim} Let $\Lambda$ be a monotone modal logic. Suppose that every full
      bisimulation between finitely generated $\sigma$-descriptive $\Lambda$-frames has an amalgam
      in $\mathrm{GFr}(\Lambda)$. Then $\Lambda$ has LIP. The same holds if we consider
      $\pi$-descriptive frames instead of $\sigma$-descriptive ones.
    \end{corollary}
    \begin{proof}
      Consider a full subordination $S : \mathfrak{A}_1 \lesssim \mathfrak{A}_2$ between finitely
      generated $\Lambda$-algebras. Put $Z := S_*$ and $\mathfrak{G}_k := (\mathfrak{A}_k)_\sigma$.
      Let $\mathfrak{G}, f_1, f_2$ be an amalgam of $Z : \mathfrak{G}_1 \simeq \mathfrak{G}_2$ such
      that $\mathfrak{G} \vDash \Lambda$. By \cref{l:126}, $\mathfrak{G}^*, f_1^{-1}, f_2^{-1}$ is
      an amalgam of the subordination $Z^* : \mathfrak{G}_1^* \lesssim \mathfrak{G}_2^*$. It remains
      to notice that $\mathfrak{G}_k^* \cong \mathfrak{A}_k$ and $Z^* = (S_*)^*$ equals $S$ up to
      this isomorphism. Thus, $\mathfrak{G}^*$ is also an amalgam of $S$. By \cref{suff:subord},
      $\Lambda$ has LIP. By $\Dmd\Box$-duality, the same holds for $\pi$-descriptive frames.
    \end{proof}
    \begin{proposition}
      \label{l:162} Let $S : \mathfrak{A}_1 \lesssim \mathfrak{A}_2$ be a subordination between
      monotone modal algebras. Suppose that a modal algebra $\mathfrak{A}$ with homomorphisms
      $g_k : \mathfrak{A}_k \to \mathfrak{A}$ is an amalgam of $S$. Then
      $\mathfrak{A}_\sigma, g_1^{-1}, g_2^{-1}$ is an amalgam of
      $S_* : (\mathfrak{A}_1)_\sigma \simeq (\mathfrak{A}_2)_\sigma$. The same holds if we replace
      $\sigma$ by $\pi$.
    \end{proposition}
    \begin{proof}
      Denote by $\mathfrak{X}$, $\mathfrak{X}_1$, and $\mathfrak{X}_2$ the underlying Stone spaces
      of $\mathfrak{A}_\sigma$, $(\mathfrak{A}_1)_\sigma$, and $(\mathfrak{A}_2)_\sigma$
      respectively. Put $f_k := g_k^{-1}$. For $Z := f_2f_1^{-1} \subseteq X_1 \times X_2$, we have
      \begin{align*}
        \llbracket a_1\rrbracket \mathrel Z^* \llbracket a_2\rrbracket &\Leftrightarrow
        Z\llbracket a_1\rrbracket \subseteq \llbracket a_2\rrbracket\\
        &\Leftrightarrow f_1^{-1}\llbracket a_1\rrbracket \subseteq
        f_2^{-1}\llbracket a_2\rrbracket\\
        &\Leftrightarrow g_1(a_1) \leq g_2(a_2)\\
        &\Leftrightarrow a_1 \mathrel S a_2.
      \end{align*}
      So, $Z^*$ equals $S$ up to the natural isomorphisms between algebras and their second duals.
      By \cref{bool-dual}, $S_*$ is the closure of $Z$. It remains to notice that $Z$ is itself
      closed as the image of a compact space $\mathfrak{X}$ under the continuous map
      $x \mapsto (f_1(x), f_2(x))$.
    \end{proof}
    Since normal $\sigma$-descriptive and $\pi$-descriptive frames are descriptive frames, from
    \cref{crit:subord,suff:bisim,l:162} we immediately obtain
    \begin{corollary}
      \label{crit:bisim-norm} A normal logic $\Lambda$ has LIP iff $\mathrm{DFr}(\Lambda)$ has BAP.
    \end{corollary}
    For a general frame $\mathcal{G} = (\mathfrak{X}, R)$ and $X' \subseteq X$, put
    $\mathcal{G}|_{X'} := (\mathfrak{X}|_{X'}, R|_{X'})$. In general, $\mathcal{G}|_{X'}$ is not a
    general frame, since $\mathcal{D}(\mathfrak{X}|_{X'})$ need not be closed under $R|_{X'}^{-1}$.
    If $\mathcal{G}|_{X'}$ is a general frame, we say that it is a \emph{subframe} of $\mathcal{G}$.
    If $\mathcal{G}$ is descriptive, then a subframe $\mathcal{G}|_{X'}$ is descriptive iff $X'$ is
    closed in $\mathfrak{X}$. A subframe $\mathcal{G}|_{X'}$ is \emph{generated} if
    $RX' \subseteq X'$. The inclusion map of a generated subframe is a morphism. For
    $V \subseteq X$, we denote by $\bar RV$ the topological closure of the set
    $R^{<\omega}V := \bigcup_{n < \omega}R^nV$.
    \begin{lemma}
      Let $\mathcal{G} = (\mathfrak{X}, R)$ be a descriptive frame, $V \subseteq X$. Then
      $\mathcal{G}|_{\bar RV}$ is the least closed generated subframe containing $V$.
    \end{lemma}
    \begin{proof}
      First, let us show that $R\bar RV \subseteq \bar RV$. Suppose that $v \in \bar RV$ and
      $v \mathrel R u$. Consider any $D \in \mathcal{D}(\mathfrak{X})$ containing $u$. Then
      $v \in R^{-1}D$, whence $R^{<\omega}V \cap R^{-1}D \neq \emptyset$. Thus,
      $R^{<\omega}V \cap D \neq \emptyset$. Since $D$ was arbitrary, $u \in \bar RV$.

      Now, for $D' \in \mathcal{D}(\mathfrak{X}|_{\bar RV})$, there is an open $U \subseteq X$ such
      that $D' = U \cap \bar RV$. By zero-dimensionality and compactness of $D'$, there is
      $D \in \mathcal{D}(\mathfrak{X})$ such that $D' \subseteq D \subseteq U$. Since
      $R\bar RV \subseteq \bar R V$, the set $(R|_{\bar RV})^{-1} D' = R^{-1}D \cap \bar RV$ is
      clopen in $\mathfrak{X}|_{\bar RV}$.

      Thus, $\mathcal{G}|_{\bar RV}$ is a closed generated subframe containing $V$. Its minimality
      is clear.
    \end{proof}
    \begin{lemma}
      \label{l:root-dec} Let $\mathcal{G}_k = (\mathfrak{X}_k, R_k)$ be either both descriptive
      frames or both Kripke frames, $Z : \mathcal{G}_1 \simeq \mathcal{G}_2$ be a bisimulation.
      Then, for each $\vec v \in Z$, the relation
      $Z_{\vec v} := Z|_{\bar R_1\{v_1\} \times \bar R_2\{v_2\}}$ is a full bisimulation between
      $\mathcal{G}_k|_{\bar R_k\{v_k\}}$.

      If, for each $\vec v \in Z$, $\mathcal{G}_{\vec v}, f_{1\vec v}, f_{2\vec v}$ is an amalgam of
      $Z_{\vec v}$, then $\mathcal{G} := \bigsqcup_{\vec v \in Z} \mathcal{G}_{\vec v}$ with
      morphisms
      \begin{gather*}
        f_k : \mathcal{G} \to \mathcal{G}_k,\quad f_k(\vec v, w) := f_{k\vec v}(w)
      \end{gather*}
      is an amalgam of $Z$.
    \end{lemma}
    \begin{proof}
      Clearly, the restrictions of bisimulations to generated subframes satisfy (zig) and (zag).
      Moreover, $Z_{\vec v} \subseteq \mathfrak{X}_1|_{\bar R_1\{v_1\}} \times \mathfrak{X}_2|_{\bar
      R_2\{v_2\}}$ is closed as a restriction of the closed relation $Z$. Since
      $v_1 \mathrel Z_{\vec v} v_2$, by iterating (zig) and (zag), we obtain
      $R_1^{<\omega}\{v_1\} \subseteq {\rm dom\,} Z_{\vec v}$ and
      $R_2^{<\omega}\{v_2\} \subseteq {\rm rng\,} Z_{\vec v}$. If $\mathcal{G}_1$ and
      $\mathcal{G}_2$ are descriptive, then the domain and range of $Z_{\vec v}$ are closed by
      \cref{l:Z-closed}. For Kripke frames, this holds trivially. Thus,
      ${\rm dom\,} Z_{\vec v} = \bar R_1\{v_1\}$ and ${\rm rng\,} Z_{\vec v} = \bar R_2\{v_2\}$,
      i.e., $Z_{\vec v}$ is full.

      Now, consider the amalgams. Since $\vec v \in Z_{\vec v} \subseteq Z$ for each $\vec v \in Z$,
      we have
      \begin{gather*}
        f_2f_1^{-1} = \bigcup_{\vec v \in Z}f_{2\vec v}f_{1\vec v}^{-1} = \bigcup_{\vec v \in
        Z}Z_{\vec v} = Z.
      \end{gather*}
      Thus, $\mathcal{G}, f_1, f_2$ is an amalgam of $Z$.
    \end{proof}
    We say that $r \in X$ is a \emph{(topo-)root} of a general frame
    $\mathcal{G} = (\mathfrak{X}, R)$ if $R^{<\omega}\{r\} = X$ ($\bar R\{r\} = X$). $\mathcal{G}$
    is \emph{(topo-)rooted} if it has at least one (topo-)root.
    \begin{corollary}
      \label{crit:bisim-root} For a normal logic $\Lambda$, the following conditions are equivalent:
      \begin{enumerate}
        \item $\Lambda$ has LIP; \label{i:u1}
        \item $\mathrm{DFr}(\Lambda)$ has BAP; \label{i:u2}
        \item every full bisimulation between finitely generated topo-rooted descriptive
              $\Lambda$-frames has an amalgam in $\mathrm{GFr}(\Lambda)$. \label{i:u3}
      \end{enumerate}
    \end{corollary}
    \begin{proof}
      \cref{i:u1} $\Leftrightarrow$ \cref{i:u2} by \cref{crit:bisim-norm}, \cref{i:u2} $\Rightarrow$
      \cref{i:u3} is clear. \cref{i:u3} $\Rightarrow$ \cref{i:u1} follows from
      \cref{suff:bisim,l:root-dec}.
    \end{proof}
    Notice that there are full bisimulations between topo-rooted frames for which no topo-rooted
    amalgams exist. Consider an irreflexive 2-cycle, i.e., the frame $(\{0, 1\}, \neq)$ and
    $Z := \{0, 1\}^2$. Clearly, $Z$ is a full bisimulation on this frame. However, $Z$ has no
    topo-rooted amalgam. Indeed, in every amalgam $(\mathfrak{X}, R), f_1, f_2$ of $Z$, the frame
    $(\mathfrak{X}, R)$ is a disjoint union of the subframes $\{w \in X \mid f_1(w) = f_2(w) \}$ and
    $\{w \in X \mid f_1(w) \neq f_2(w)\}$.
  \subsection{Characterization via Kripke frames}
    \begin{proposition}
      \label{suff:bisim-can} Suppose that a monotone modal logic $\Lambda$ is finitely $\sigma$- or
      $\pi$-canonical and its class of neighborhood frames has BAP. Then $\Lambda$ has LIP.
    \end{proposition}
    \begin{proof}
      By $\Dmd\Box$-duality, it is sufficient to consider finitely $\sigma$-canonical $\Lambda$. Let
      $Z : \mathfrak{G}_1 \simeq \mathfrak{G}_2$ be a full bisimulation between finitely generated
      $\sigma$-descriptive $\Lambda$-frames. Then $Z$ is a bisimulation between the underlying
      neighborhood frames $\mathfrak{F}_1$ and $\mathfrak{F}_2$. By finite $\sigma$-canonicity,
      $\mathfrak{F}_1$ and $\mathfrak{F}_2$ are $\Lambda$-frames. By BAP, there is an amalgam
      $\mathfrak{F}, f_1, f_2$ of $Z : \mathfrak{F}_1 \simeq \mathfrak{F}_2$ with a $\Lambda$-frame
      $\mathfrak{F}$. Notice that morphisms $f_k : \mathfrak{F} \to \mathfrak{F}_k$ are, a fortiori,
      morphisms from $\mathfrak{F}$ to $\mathfrak{G}_k$. So, $\mathfrak{F}, f_1, f_2$ is an amalgam
      of $Z : \mathfrak{G}_1 \simeq \mathfrak{G}_2$. Thus, $\Lambda$ has LIP by \cref{suff:bisim}.
    \end{proof}
    \begin{proposition}
      \label{suff:bisim-can-norm} Suppose that a normal modal logic $\Lambda$ is finitely canonical
      and every full bisimulation between rooted Kripke $\Lambda$-frames has an amalgam in
      $\mathrm{KFr}(\Lambda)$. Then $\Lambda$ has LIP.
    \end{proposition}
    \begin{proof}
      By \cref{l:root-dec}, $\mathrm{KFr}(\Lambda)$ has BAP in this case. Then argue as in
      \cref{suff:bisim-can} (normal $\sigma$-descriptive frames are descriptive, hence their
      underlying frames are, in fact, Kripke frames).
    \end{proof}
    We do not know, however, if $\mathrm{KFr}(\Lambda)$ has BAP for every canonical normal modal
    logic $\Lambda$ with LIP. One can show that this holds if $\Lambda$ has \emph{bounded
    branching}, i.e., if it proves the formula
    \begin{gather*}
      {\rm Alt}_n := \bigwedge_{0\leq i\leq n}\Dmd p_i \to \bigvee_{0\leq i<j\leq n}\Dmd(p_i \wedge
      p_j)
    \end{gather*}
    for some $n \geq 1$. Recall that ${\rm Alt}_n$ is canonical and $(X, R) \vDash {\rm Alt}_n$ iff
    ${|R\{w\}| \leq n}$ for all $w \in X$.
    \begin{proposition}
      \label{crit:branch} Let $\Lambda$ be a canonical normal logic with bounded branching. Then
      $\Lambda$ has LIP iff $\mathrm{KFr}(\Lambda)$ has BAP.
    \end{proposition}
    \begin{proof}
      We only need to prove the forward implication; the backward one follows from
      \cref{suff:bisim-can-norm}. Suppose that $\Lambda$ has LIP. Let $Z$ be a full bisimulation
      between $\Lambda$-frames $\mathcal{F}_k = (X_k, R_k)$. Consider descriptive frames
      $\hat{\mathcal{F}}_k := (\mathcal{F}_k^*)_*$. By \cref{bool-dual,s-to-b,b-to-s},
      $\hat Z := (Z^*)_*$ is a full bisimulation between $\hat{\mathcal{F}}_1$ and
      $\hat{\mathcal{F}}_2$. By \cref{crit:bisim-norm}, there is an amalgam
      $\mathcal{G}', f_1', f_2'$ of $\hat Z$, where
      $\mathcal{G}' = (\mathfrak{X}', R') \in \mathrm{DFr}(\Lambda)$. Since $\Lambda$ is canonical,
      the underlying Kripke frame $\mathcal{F}' := (X', R') \in \mathrm{KFr}(\Lambda)$.

      For $w_k \in X_k$, denote by $\hat w_k$ the principal ultrafilter in $\mathcal{P}(X_k)$
      generated by $w_k$. Then $\iota_k : w_k \mapsto \hat w_k$ is an isomorphism between
      $\mathcal{F}_k$ and the subframe $\hat{\mathcal{F}}_k|_{V_k}$, where
      $V_k := \{\hat w_k \mid w_k \in X_k\}$ (see~\cite[Proposition 10.12]{ChZa97}). Moreover, if
      $\hat w_k \mathrel{\hat R_k} u$ for some $u \in \mathcal{U}(\mathcal{P}(X_k))$, then
      $R_k\{w_k\} \in u$ and, since $R_k\{w_k\}$ is finite, $u$ is principal. Thus,
      $\hat{\mathcal{F}}_k|_{V_k}$ is a generated subframe of $\hat{\mathcal{F}}_k$. Now, put
      \begin{gather*}
        X := \{ w \in X' \mid f_1'(w) \in V_1 \text{ and } f_2'(w) \in V_2 \}.
      \end{gather*}
      Notice that, if $X \ni w \mathrel R' v$, then $V_k \ni f_k'(w) \mathrel{\hat R_k} f_k'(v)$
      and, since $\hat{\mathcal{F}}_k|_{V_k}$ are generated, $f_k'(v) \in V_k$, i.e., $v \in X$.
      Thus, $\mathcal{F} := \mathcal{F}'|_X$ is a generated subframe of $\mathcal{F}'$. In
      particular, $\mathcal{F} \vDash \Lambda$. Moreover, $f_k := \iota_k^{-1}f_k'|_X$ are morphisms
      from $\mathcal{F}$ to $\mathcal{F}_k$. Since
      ${\rm dom\,} (\iota_2^{-1}f_2)' \cap {\rm rng\,} ((f_1')^{-1}\iota_1) = X$, we have
      \begin{gather*}
        f_2f_1^{-1} = \iota_2^{-1}f_2'(f_1')^{-1}\iota_1 = \iota_2^{-1}\hat Z\iota_1 = Z,
      \end{gather*}
      where the last equality follows from \cref{bool-dual}, since principal ultrafilters are
      isolated. Thus, $\mathcal{F}, f_1, f_2$ is an amalgam of $Z$.
    \end{proof}
    A logic is \emph{tabular} if it is a logic of some finite modal algebra. All tabular normal
    logics are canonical, so the above criterion is applicable to them. Moreover, we can simplify it
    further, considering only bisimulations on a single finite frame.
    \begin{lemma}
      \label{l:subred} Let $\Lambda = \mathrm{Log\,} \mathcal{F}_0$ for a finite Kripke frame
      $\mathcal{F}_0$. Then every rooted Kripke $\Lambda$-frame is a morphic image of a generated
      subframe of $\mathcal{F}_0$.
    \end{lemma}
    \begin{proof}
      Let $\mathcal{F}$ be a rooted $\Lambda$-frame. Then $\mathcal{F}^*$ is a subdirectly
      irreducible $\Lambda$-algebra. By J\'onsson's lemma~\cite{Jon67}, $\mathcal{F}^*$ is a
      homomorphic image of some subalgebra of $\mathcal{F}_0^*$. By duality, $\mathcal{F}$ is a
      generated subframe of a morphic image of $\mathcal{F}_0$. It remains to notice that every
      generated subframe of a morphic image of $\mathcal{F}_0$ is a morphic image of some generated
      subframe of $\mathcal{F}_0$.
    \end{proof}
    Notice that \cref{l:subred} can also be proved without algebraic semantics using Jankov--Fine
    formulas for finite frames (see~\cite[\S 1.14]{GSS09}).
    \begin{proposition}
      \label{crit:norm-tab} Let $\Lambda = \mathrm{Log\,} \mathcal{F}_0$ for a finite Kripke frame
      $\mathcal{F}_0$. Then $\Lambda$ has LIP iff every (not necessarily full) bisimulation on
      $\mathcal{F}_0$ has an amalgam in $\mathrm{KFr}(\Lambda)$.
    \end{proposition}
    \begin{proof}
      Since every bisimulation $Z$ is a full bisimulation between generated subframes
      ${\rm dom\,} Z$ and ${\rm rng\,} Z$, the forward implication follows from \cref{crit:branch}.
      For the converse, consider bisimulation $Z : \mathcal{F}_1 \simeq \mathcal{F}_2$ between
      rooted $\Lambda$-frames. By \cref{l:subred}, there are generated subframes
      $\mathcal{F}_0^1, \mathcal{F}_0^2$ of $\mathcal{F}_0$ with morphisms
      $\pi_k : \mathcal{F}_0^k \twoheadrightarrow \mathcal{F}_k$. Let $\mathcal{F}, f_1, f_2$ be an
      amalgam of the bisimulation $Z_0 := \pi_2^{-1}Z\pi_1$ on $\mathcal{F}_0$. Then
      \begin{gather*}
        (\pi_2f_2)(\pi_1f_1)^{-1} = \pi_2Z_0\pi_1^{-1} = \pi_2\pi_2^{-1}Z\pi_1\pi_1^{-1} = Z.
      \end{gather*}
      Thus, $\mathcal{F}, \pi_1f_1, \pi_2f_2$ is an amalgam of $Z$. By \cref{suff:bisim-can-norm},
      $\Lambda$ has LIP.
    \end{proof}
 \section{Bisimulation products}
  \label{s:bisim-products} Let $Z : \mathfrak{F}_1 \simeq \mathfrak{F}_2$ be a full bisimulation
  between neighborhood frames. Suppose that $\Box : \mathcal{P}(Z) \to \mathcal{P}(Z)$ is such that
  projection maps $\pi_k : (w_1, w_2) \mapsto w_k$ are morphisms from $\mathfrak{F} := (Z, \Box)$
  onto $\mathfrak{F}_k$. In this case, \cref{eq:bisim-am} is trivially satisfied, whence
  $\mathfrak{F}, \pi_1, \pi_2$ is an amalgam of $Z$. We say that $\mathfrak{F}$ is a
  \emph{bisimulation product} of $\mathfrak{F}_1$ and $\mathfrak{F}_2$.

  For a full bisimulation $Z$ between Kripke frames $\mathcal{F}_k = (X_k, R_k)$, it is natural to
  consider \emph{subdirect bisimulation products}, i.e., frames of the form
  $\mathcal{F} = (Z, R_\times)$, where
  \begin{gather*}
    (w_1, w_2) \mathrel R_\times (v_1, v_2) \Leftrightarrow w_1 \mathrel R_1 v_1 \text{ and } w_2
    \mathrel R_2 v_2.
  \end{gather*}
  Marx showed that every canonical normal logic whose class of frames is closed under subdirect
  bisimulation products has CIP~\cite[\S 5.2]{Marx95}. From \cref{suff:bisim-can-norm}, we
  immediately obtain a stronger result:
  \begin{corollary}
    \label{c:subdir-prod} Suppose that a normal logic $\Lambda$ is finitely canonical and
    $\mathrm{KFr}(\Lambda)$ is closed under subdirect bisimulation products. Then $\Lambda$ has LIP.
  \end{corollary}
  It is easy to see that first-order universal Horn sentences are preserved under binary subdirect
  products. Thus, from \cref{c:subdir-prod}, we immediately obtain
  \begin{corollary}
    Suppose that a normal modal logic $\Lambda$ is finitely canonical and $\mathrm{KFr}(\Lambda)$ is
    definable by universal Horn sentences. Then $\Lambda$ has LIP.
  \end{corollary}
  This result was proven syntactically in~\cite{Kuzn16}.

  For a full bisimulation $Z$ between monotone neighborhood frames $\mathfrak{F}_k = (X_k, \Box_k)$,
  it is natural to consider \emph{minimal} and \emph{maximal bisimulation products}, i.e., frames of
  the form $(Z, \Box_\mathrm{min})$ and $(Z, \Box_\mathrm{max})$, where $\Box_\mathrm{min}$ and
  $\Box_\mathrm{max}$ are the least and the greatest monotone operators such that $\pi_1$ and
  $\pi_2$ are morphisms. Hansen observed that an argument analogous to Marx's shows that every
  $\sigma$- or $\pi$-canonical monotone logic whose class of neighborhood frames is closed under any
  of these bisimulation products has CIP~\cite[\S 9]{Han03}. From \cref{suff:bisim-can}, we
  immediately obtain a stronger result:
  \begin{corollary}
    \label{c:min-max-prod} Suppose that a monotone logic $\Lambda$ is finitely $\sigma$- or
    $\pi$-canonical and its class of neighborhood frames is closed under minimal or maximal
    bisimulation products (any of the four combinations is sufficient). Then $\Lambda$ has LIP.
  \end{corollary}
  Hansen also showed~\cite[Proposition 9.9]{Han03} that several formulas are preserved under minimal
  bisimulation products:
  \begin{gather*}
    {\rm AN} := \Box\top,\quad {\rm AP} := \Dmd\top,\quad {\rm AT} := p \to \Dmd p,\\
    {\rm A}4 := \Dmd\Dmd p \to \Dmd p,\quad {\rm AD} := \Box p \to \Dmd p.
  \end{gather*}
  Notice that ${\rm AN}$ and ${\rm AP}$ are variable-free. It is easy to see that all variable-free
  formulas are preserved under arbitrary bisimulation products. Indeed, the value of a variable-free
  formula $\varkappa$ is independent of the valuation of variables. Hence, if
  $\pi_1 : \mathfrak{F} \twoheadrightarrow \mathfrak{F}_1$ is a morphism, then the value of
  $\varkappa$ in $\mathfrak{F}$ is the full preimage of the value of $\varkappa$ in
  $\mathfrak{F}_1$. The remaining formulas are of the form $\alpha(p) \to \Dmd p$, where $\alpha$ is
  positive. We will show that, in fact, all formulas of this form are preserved under minimal
  bisimulation products.
  \subsection[Proving LIP for monotone logics via bisimulation products]{Proving LIP for monotone logics via bisimulation products\footnote{The results in this section previously appeared in \cite{DvoLPP} and are included here for completeness.}}
    We will prove the following theorem.
    \begin{theorem}
      \label{mon-LIP} Let $\Lambda = \mathrm{EM} + \Gamma$, where every formula from $\Gamma$ is
      either variable-free or of the form $\alpha(p) \to \Dmd p$ with positive $\alpha$. Then
      $\Lambda$ has LIP.
    \end{theorem}
    By $\Dmd\Box$-duality, we immediately obtain
    \begin{corollary}
      Let $\Lambda = \mathrm{EM} + \Gamma$, where every formula from $\Gamma$ is either
      variable-free or of the form $\alpha(p) \to \Box p$ with positive $\alpha$. Then $\Lambda$ has
      LIP.
    \end{corollary}
    In view of \cref{c:min-max-prod,han-can}, to prove \cref{mon-LIP} it is sufficient to show that
    formulas of the form $\alpha(p) \to \Dmd p$ are preserved under minimal bisimulation products.

    Let $Z : \mathfrak{F}_1 \simeq \mathfrak{F}_2$ be a full bisimulation between monotone
    neighborhood frames $\mathfrak{F}_k = (X_k, \Box_k)$, $\mathfrak{F} = (Z, \Box)$. Then $\pi_k$
    are morphisms $\mathfrak{F} \twoheadrightarrow \mathfrak{F}_k$ iff $\Box$ satisfies
    \begin{gather}
      \Box\pi_k^{-1}V_k = \pi_k^{-1}\Box_kV_k
      \quad\text{ for $V_k \subseteq X_k$, $k = 1, 2$}. \label{eq:prod-morph}
    \end{gather}
    Equivalently, we could impose the same condition on $\Dmd$ and $\Dmd_k$.

    Observe that the following equalities hold:
    \begin{gather*}
      \pi_1\pi_1^{-1} = 1_{X_1},\quad \pi_2\pi_2^{-1} = 1_{X_2},\quad \pi_2\pi_1^{-1} = Z,\quad
      \pi_1\pi_2^{-1} = Z^{-1}.
    \end{gather*}
    Now, let us express $\Box_\mathrm{min}$ and $\Box_\mathrm{max}$ explicitly:
    \begin{lemma}
      For $\# \in \{\Box, \Dmd\}$, consider the following operators on $\mathcal{P}(Z)$:
      \begin{align*}
        \#_\mathrm{max} V &:= \pi_1^{-1}\#_1\pi_1 V \cap \pi_2^{-1}\#_2\pi_2 V,\\
        \#_\mathrm{min} V &:= \pi_1^{-1}\#_1{-}\pi_1{-} V \cup \pi_2^{-1}\#_2{-}\pi_2{-} V.
      \end{align*}
      Then $\Box_\mathrm{min}$ and $\Box_\mathrm{max}$ are the least and the greatest monotone
      operators satisfying \cref{eq:prod-morph}, in agreement with the earlier definition. Their
      duals are $\Dmd_\mathrm{max}$ and $\Dmd_\mathrm{min}$ respectively.
    \end{lemma}
    \begin{proof}
      First, let us show that $\#_\mathrm{max}$ satisfies \cref{eq:prod-morph} with $\#$ in place of
      $\Box$. Consider the case $k = 1$ ($k = 2$ is symmetric). For $V_1 \subseteq X_1$,
      \begin{gather*}
        \#_\mathrm{max} \pi_1^{-1}V_1 = \pi_1^{-1}\#_1\pi_1 \pi_1^{-1}V_1 \cap \pi_2^{-1}\#_2\pi_2
        \pi_1^{-1}V_1 = \pi_1^{-1}\#_1 V_1 \cap \pi_2^{-1}\#_2 ZV_1
      \end{gather*}
      and $\pi_2^{-1}\#_2Z V_1 \supseteq \pi_2^{-1}Z\#_1 V_1 = \pi_2^{-1}\pi_2\pi_1^{-1} \#_1V_1
      \supseteq \pi_1^{-1}\#_1V_1$.

      Now, suppose that a monotone operator $\#$ satisfies~\cref{eq:prod-morph}. Since
      $\pi_k^{-1}\pi_k \geq 1_Z$, $\#V \subseteq \#\pi_k^{-1}\pi_k V = \pi_k^{-1}\#_k\pi_k V$ for
      $V \subseteq Z$. Thus, $\#V \subseteq \#_\mathrm{max} V$.

      So, $\Box_\mathrm{max}$ and $\Dmd_\mathrm{max}$ are the greatest monotone operators satisfying
      the respective morphism conditions. The remaining claims follow by Boolean duality, since
      $\Box_\mathrm{min} = {-}\Dmd_\mathrm{max}{-}$ and
      $\Dmd_\mathrm{min} = {-}\Box_\mathrm{max}{-}$.
    \end{proof}

    Let $\mathfrak{F} = (X, \Box)$ be a neighborhood frame. Then each formula $\alpha(p)$ with no
    variables other than $p$ defines the operator
    $\alpha_\mathfrak{F} : \mathcal{P}(X) \to \mathcal{P}(X)$ by
    $\alpha_\mathfrak{F}(V) := \vartheta_V(\alpha)$, where $\vartheta_V$ is the valuation mapping
    $p$ to $V$. If $\alpha$ is positive, then $\alpha_\mathfrak{F}$ is monotone.
    \begin{proposition}
      \label{prod-preserv} Formulas of the form $\alpha(p) \to \Dmd p$, where $\alpha(p)$ is
      positive, are preserved under minimal bisimulation products.
    \end{proposition}
    \begin{proof}
      Let $\mathfrak{F} = (Z, \Box)$ be a bisimulation product of monotone neighborhood frames
      $\mathfrak{F}_1$ and $\mathfrak{F}_2$. Since $\alpha_\mathfrak{F}$ is monotone and
      $\pi_k^{-1}\pi_k \geq 1_Z$, for $V \subseteq Z$,
      \begin{gather*}
        \alpha_\mathfrak{F} V \subseteq \bigcap_{k}\alpha_\mathfrak{F}\pi_k^{-1}\pi_k V =
        \bigcap_{k}\pi_k^{-1}\alpha_{\mathfrak{F}_k}\pi_k V.
      \end{gather*}
      Now, if $\alpha(p) \to \Dmd p$ is valid in both $\mathfrak{F}_1$ and $\mathfrak{F}_2$, then
      \begin{gather*}
        \bigcap_{k}\pi_k^{-1}\alpha_{\mathfrak{F}_k}\pi_k V \subseteq
        \bigcap_{k}\pi_k^{-1}\Dmd_k\pi_k V = \Dmd_\mathrm{max} V.
      \end{gather*}
      Thus, if $\Box = \Box_\mathrm{min}$, then $\alpha_\mathfrak{F} V \subseteq \Dmd V$, i.e.,
      $\alpha(p) \to \Dmd p$ is valid in $\mathfrak{F}$.
    \end{proof}
  \subsection{Limitations of the bisimulation product approach}
    For a canonical normal modal logic $\Lambda$, consider the following properties:
    \begin{enumerate}
      \item $\Lambda$ has LIP; \label{i:n-1}
      \item $\mathrm{KFr}(\Lambda)$ has BAP; \label{i:n-2}
      \item For each full bisimulation $Z$ between Kripke $\Lambda$-frames, there is a bisimulation
            product $(Z, R)$ such that $(Z, R) \vDash \Lambda$; \label{i:n-3}
      \item $\mathrm{KFr}(\Lambda)$ is closed under subdirect bisimulation products. \label{i:n-4}
    \end{enumerate}
    By \cref{crit:branch}, \cref{i:n-1} $\Leftrightarrow$ \cref{i:n-2} whenever $\Lambda$ has
    bounded branching. It is clear that \cref{i:n-4} $\Rightarrow$ \cref{i:n-3} $\Rightarrow$
    \cref{i:n-2}. In this section, we will show that the converse implications \cref{i:n-2}
    $\Rightarrow$ \cref{i:n-3} and \cref{i:n-3} $\Rightarrow$ \cref{i:n-4} do not hold even for
    tabular $\Lambda$.
    \begin{proposition}
      The logic of the frame $\mathcal{F}_\rightarrow := (\{0, 1\}, \leq)$ satisfies \cref{i:n-3}
      but not \cref{i:n-4}.
    \end{proposition}
    \begin{proof}
      To show that $\Lambda := \mathrm{Log\,} \mathcal{F}_\rightarrow$ does not satisfy
      \cref{i:n-4}, consider the total relation $Z := \{0, 1\}^2$ on $\mathcal{F}_\rightarrow$.
      Clearly, $Z$ is a full bisimulation on $\mathcal{F}_\rightarrow$ and
      $\Lambda \vdash {\rm Alt}_2$. However, in the subdirect bisimulation product
      $\mathcal{F} := (Z, R_\times)$, the world $(0, 0)$ has four successors. Therefore,
      $\mathcal{F} \nvDash \Lambda$.

      Now, let $Z : \mathcal{F}_1 \simeq \mathcal{F}_2$ be a full bisimulation between arbitrary
      $\Lambda$-frames. By \cref{l:subred}, each world $w_k \in X_k$ has a unique maximal successor
      $t_k(w_k)$ and $R_k\{w_k\} = \{ w_k, t_k(w_k) \}$. Put $t(\vec w) := (t_1(w_1), t_2(w_2))$. If
      $w_1 \mathrel Z w_2$, then, by (zig) and (zag), $t_1(w_1) \mathrel Z t_2(w_2)$.

      Consider the frame $\mathcal{F} := (Z, R)$, where $R\{\vec w\} = \{\vec w, t(\vec w)\}$. Since
      $t^2(\vec w) = t(\vec w)$, every subframe of $\mathcal{F}$ generated by a single world is
      isomorphic to a generated subframe of $\mathcal{F}_\rightarrow$. Hence,
      $\mathcal{F} \vDash \Lambda$. Moreover, for $\vec w \in Z$,
      \begin{gather*}
        \pi_k R \{\vec w\} = \{w_k, t_k(w_k)\} = R_k \pi_k \{\vec w\}.
      \end{gather*}
      Thus, $\pi_k$ are morphisms and $\mathcal{F}$ is a bisimulation product.
    \end{proof}
    \begin{proposition}
      The logic of the frame $\mathcal{F}_\triangle := (\{0, 1, 2\}, \neq)$ satisfies \cref{i:n-2}
      but not \cref{i:n-3}.
    \end{proposition}
    \begin{proof}
      To show that $\Lambda := \mathrm{Log\,} \mathcal{F}_\triangle$ does not satisfy \cref{i:n-3},
      consider the frame
      \begin{gather*}
        \mathcal{F}_{{\circ\bullet}} := (\{\circ, \bullet\}, R_{{\circ\bullet}}),\quad \text{where }
        R_{{\circ\bullet}} := \{(\circ, \circ), (\circ, \bullet), (\bullet, \circ)\},
      \end{gather*}
      and the total relation $Z := \{\circ, \bullet\}^2$. It is easy to see that $0 \mapsto \circ$,
      $1 \mapsto \circ$, $2 \mapsto \bullet$ is a morphism
      $\mathcal{F}_\triangle \twoheadrightarrow \mathcal{F}_{{\circ\bullet}}$, whence
      $\mathcal{F}_{{\circ\bullet}}$ is a $\Lambda$-frame. It is also clear that $Z$ is a full
      bisimulation on $\mathcal{F}_{{\circ\bullet}}$.

      Let $R$ be any relation on $Z$ making both projections bounded morphisms. Since the only
      $R_{{\circ\bullet}}$-successor of $\bullet$ is $\circ$,
      $(\bullet, \bullet) \mathrel R (\circ, \circ)$. Moreover, since $\circ$ is reflexive,
      $(\bullet, \circ) \mathrel R (\circ, \circ)$ and $(\circ, \bullet) \mathrel R (\circ, \circ)$.
      Suppose that $(Z, R) \vDash \Lambda$. Then $R$ is symmetric, whence $(\circ, \circ)$ sees
      three distinct worlds: $(\bullet, \bullet)$, $(\bullet, \circ)$, and $(\circ, \bullet)$.
      However, $\Lambda \vdash {\rm Alt}_2$. Contradiction.

      Now, let us show that $\mathrm{KFr}(\Lambda)$ has BAP. Let $Z$ be a bisimulation on
      $\mathcal{F}_\triangle$. Suppose that $w_1 \mathrel Z w_2$. Put
      $U_k := \{0, 1, 2\} \setminus \{w_k\}$. By (zig) and (zag), $Z \cap (U_1 \times U_2)$ is a
      full relation between two-element sets. It is easy to see that every such relation contains a
      bijection. Hence, there is a permutation $h$ of $\{0, 1, 2\}$ such that $h(w_1) = w_2$ and
      $h \subseteq Z$. Since every permutation is an automorphism of $\mathcal{F}_\triangle$, we
      have
      \begin{gather*}
        Z = \bigcup\mathcal{H},\quad \text{where } \mathcal{H} := \{ h \in {\rm
        Aut}(\mathcal{F}_\triangle) \mid h \subseteq Z \}.
      \end{gather*}
      Now, put $\mathcal{F} := \bigsqcup_{h \in \mathcal{H}}\mathcal{F}_\triangle$ and define
      morphisms $f_k : \mathcal{F} \to \mathcal{F}_\triangle$ by
      \begin{gather*}
        f_1(h, w) := w \quad\text{and}\quad f_2(h, w) := h(w).
      \end{gather*}
      Clearly, $\mathcal{F} \vDash \Lambda$ and $f_2f_1^{-1} = \bigcup\mathcal{H} = Z$. Thus,
      $\mathcal{F}, f_1, f_2$ is an amalgam of $Z$. By \cref{crit:norm-tab}, $\Lambda$ has LIP and,
      hence, $\mathrm{KFr}(\Lambda)$ has BAP.
    \end{proof}

  \section{Amalgamation of rooted algebras}
  \label{s:appendix} Consider the following classes of normal modal algebras: a nontrivial algebra
  $\mathfrak{A}$ is
  \begin{itemize}
    \item \emph{finitely indecomposable} if it is not isomorphic to a nontrivial finite subdirect
          product;
    \item \emph{rooted} if there is an ultrafilter $u$ in it such that the normal filter
          \begin{gather}
            \nabla_u := \{ a \in A \mid \Box^n a \in u \text{ for all } n \geq 0 \} \label{eq:nabla}
          \end{gather}
          contains only $\top$;
    \item \emph{subdirectly irreducible} if it is not isomorphic to a nontrivial subdirect product.
  \end{itemize}
  \begin{proposition}
    Let $\mathfrak{A}$ be a nontrivial normal modal algebra, $\mathcal{G} := \mathfrak{A}_*$ be its
    dual descriptive frame. Then
    \begin{enumerate}
      \item $\mathfrak{A}$ is finitely indecomposable $\Leftrightarrow$ $\mathcal{G}$ is not a
            finite union of its proper closed generated subframes. \label{i:r1}
      \item $\mathfrak{A}$ is rooted $\Leftrightarrow$ $\mathcal{G}$ is topo-rooted. \label{i:r2}
      \item $\mathfrak{A}$ is subdirectly irreducible $\Leftrightarrow$ the set of topo-roots of
            $\mathcal{G}$ has a non-empty interior. \label{i:r3}
    \end{enumerate}
  \end{proposition}
  \begin{proof}
    \cref{i:r1} easily follows from the fact that the lattice of congruences of $\mathfrak{A}$ is
    anti-isomorphic to the lattice of closed generated subframes of $\mathcal{G}$
    (see~\cite[p.283]{SV88}). To prove \cref{i:r2} it is sufficient to check that
    $\nabla_u = \{\top\}$ iff $u$ is a topo-root of $\mathcal{G}$. \cref{i:r3} was proved by Yde
    Venema~\cite{Ven04}.
  \end{proof}
  Now, it is easy to see that all subdirectly irreducible algebras are rooted and all rooted
  algebras are finitely indecomposable. Sambin~\cite{Sam99} showed that there is a rooted transitive
  descriptive frame whose dual algebra is not subdirectly irreducible. The remaining two notions are
  also distinct:
  \begin{proposition}
    There is a descriptive frame without topo-roots such that its dual algebra is finitely
    indecomposable.
  \end{proposition}
  \begin{proof}
    Consider the frame $\mathcal{G} = (\omega + 1, R)$, where $\omega + 1$ is equipped with the
    order topology and $R = \{(n + 1, n) \mid n < \omega\} \cup \{(\omega, \omega)\}$. It clearly
    has no topo-roots (for $n \in \omega$, $\bar R\{n\} = [0; n]$, $\bar R\{\omega\} = \{\omega\}$).
    At the same time, $\mathcal{G}$ has no proper infinite closed generated subframes (an infinite
    closed generated subframe must contain an unbounded sequence of natural numbers, whence all
    naturals and $\omega$ as a limit point). Thus, $\mathcal{G}$ is not a finite union of its proper
    closed generated subframes and $\mathcal{G}^*$ is finitely indecomposable.
  \end{proof}
  Maksimova used finitely indecomposable algebras to obtain weaker sufficient conditions for CIP in
  terms of amalgamation properties. In particular, from \cite[Theorem 7.7]{GabMaks05}, it follows
  that
  \begin{corollary}
    \label{crit:cip-root} A normal logic $\Lambda$ has CIP iff every span
    ${\mathfrak{A}_1 \hookleftarrow \mathfrak{A}_0 \hookrightarrow \mathfrak{A}_2}$ with finitely
    generated finitely indecomposable $\Lambda$-algebras $\mathfrak{A}_1, \mathfrak{A}_2$ has a
    superamalgam in $\mathrm{Alg}(\Lambda)$.
  \end{corollary}
  At the same time, applying duality to \cref{crit:bisim-root}, we obtain
  \begin{corollary}
    \label{crit:alg-root} A normal logic $\Lambda$ has LIP iff every full subordination between
    finitely generated rooted $\Lambda$-algebras has an amalgam in $\mathrm{Alg}(\Lambda)$.
  \end{corollary}
  Note the following differences between these criteria:
  \begin{enumerate}
    \item In \cref{crit:cip-root}, we have finitely indecomposable algebras instead of rooted ones.
          \label{i:d1}
    \item In \cref{crit:alg-root}, we have amalgamation of subordinations not spans. \label{i:d2}
  \end{enumerate}
  It turns out that~\cref{i:d2} is essential but~\cref{i:d1} is not. In fact, one can strengthen
  \cite[Lemma~2.31]{GabMaks05} as follows:
  \begin{lemma}
    Let $u$ be an ultrafilter in a normal algebra $\mathfrak{A}$, $\nabla_u$ be the normal filter
    defined by~\cref{eq:nabla}. Then the quotient algebra $\mathfrak{A}' := \mathfrak{A}/\nabla_u$
    is rooted.
  \end{lemma}
  \begin{proof}
    Let $\rho : \mathfrak{A} \twoheadrightarrow \mathfrak{A}'$ be the canonical epimorphism. Since
    $\nabla_u \subseteq u$, there is an ultrafilter $u'$ in $\mathfrak{A}'$ such that
    $\rho^{-1}u' = u$. Since $\rho$ is a homomorphism, $\rho^{-1}\nabla_{u'} = \nabla_u$. Hence,
    $\nabla_{u'} = \rho(\nabla_u) = \{\top\}$. Thus, $\mathfrak{A}'$ is rooted.
  \end{proof}
  Following the proof of \cite[Theorem 7.7]{GabMaks05}, we can now strengthen \cref{crit:cip-root}
  by replacing finitely indecomposable algebras with rooted ones. However, we cannot replace
  subordinations with spans in \cref{crit:alg-root}.
  \begin{proposition}
    \label{ex:inj-am} There is a tabular transitive modal logic $\Lambda$ without LIP such that
    every span $\mathfrak{A}_1 \hookleftarrow \mathfrak{L}_0 \hookrightarrow \mathfrak{A}_2$ with
    finitely generated rooted $\Lambda$-algebras $\mathfrak{A}_1, \mathfrak{A}_2$ has a superamalgam
    in $\mathrm{Alg}(\Lambda)$.
  \end{proposition}
  \begin{proof}
    Let $\Lambda$ be the logic of the three-element transitive chain with a reflexive endpoint:
    \begin{gather*}
      \mathcal{F}_0 = (\{0, 1, 2\}, R_0),\quad \text{where } w \mathrel R_0 v :\Leftrightarrow w < v
      \text{ or } w = v = 2.
    \end{gather*}
    Consider the bisimulation $Z := \{(0, 0), (1, 2), (2, 1), (2, 2)\}$ on $\mathcal{F}_0$. We claim
    that there is no amalgam of $Z$ in $\mathrm{KFr}(\Lambda)$, whence, by \cref{crit:branch},
    $\Lambda$ does not have LIP. Indeed, let $\mathcal{F} = (X, R), f_1, f_2$ be an amalgam of $Z$.
    Consider a world $x$ such that $f_1(x) = f_2(x) = 0$. Since $0 \mathrel R_0 1$, there are worlds
    $y_1, y_2 \in R\{x\}$ such that $f_1(y_1) = f_2(y_2) = 1$. Then $f_2(y_1) = f_1(y_2) = 2$.
    Hence, neither $y_1 \mathrel R y_2$ nor $y_2 \mathrel R y_1$. Thus, $\mathcal{F}$ is not a
    $\Lambda$-frame.

    Now, consider a span $\mathfrak{A}_1 \overset{f_1}{\hookleftarrow} \mathfrak{L}_0
    \overset{f_2}{\hookrightarrow} \mathfrak{A}_2$ with finitely generated rooted $\Lambda$-algebras
    $\mathfrak{A}_1, \mathfrak{A}_2$. Since $\Lambda$ is tabular, $\mathfrak{A}_k$ are finite. By
    \cref{l:subred}, their dual frames are morphic images of generated subframes of $\mathcal{F}_0$.
    There are only three such frames up to isomorphism: $\mathcal{F}_0$,
    $\mathcal{F}_1 := \mathcal{F}_0|_{\{1, 2\}}$, and $\mathcal{F}_2 := \mathcal{F}_0|_{\{2\}}$. So,
    we may assume that $\mathfrak{A}_k = \mathcal{F}_{i_k}^*$, where $i_k \in \{0, 1, 2\}$. Let
    $Z : \mathcal{F}_{i_1} \simeq \mathcal{F}_{i_2}$ be the bisimulation corresponding to the span,
    i.e.,
    \begin{gather*}
      w_1 \mathrel Z w_2 :\Leftrightarrow \A{ c \in L_0}\bigl(w_1 \in f_1(c) \Rightarrow w_2 \in
      f_2(c)\bigr).
    \end{gather*}
    Notice that, for $V \in A_k$, $2 \in V \Leftrightarrow \Box V \neq \emptyset$. Since $f_k$ is an
    embedding, for each $c \in L_0$,
    \begin{gather*}
      2 \in f_k(c) \Leftrightarrow f_k(\Box c) \neq \emptyset \Leftrightarrow \Box c \neq \bot.
    \end{gather*}
    In particular, $2 \mathrel Z 2$.

    Put $s(0) := 1$, $s(1) = s(2) := 2$.
    \begin{claim}
      \label{claim:1} If $w_1 \mathrel Z w_2$, then $s(w_1) \mathrel Z s(w_2)$.
    \end{claim}
    \begin{proof}
      If $w_2 \neq 0$, then $R_0\{w_2\} = \{s(w_2)\}$, so the desired conclusion follows from (zig).
      Similarly, if $w_1 \neq 0$, it follows from (zag).

      It remains to consider $w_1 = w_2 = 0$. Suppose that $(1, 1) \notin Z$. Then, by (zig) and
      (zag), $1 \mathrel Z 2$ and $2 \mathrel Z 1$. Hence, for each $c \in L_0$,
      $1 \in f_1(c) \Rightarrow 2 \in f_2(c)$ and $2 \in f_1(c) \Rightarrow 1 \in f_2(c)$. Since
      $2 \in f_1(c) \Leftrightarrow 2 \in f_2(c)$, $1 \in f_1(c) \Rightarrow 1 \in f_2(c)$. Thus,
      $1 \mathrel Z 1$. Contradiction.
    \end{proof}
    Now, put $\mathcal{F} := \bigsqcup_{\vec v \in Z}\mathcal{F}_0$ and define morphisms
    $g_k : \mathcal{F} \to \mathcal{F}_{i_k}$ by
    \begin{gather*}
      g_k(\vec v, j) := s^j(v_k)\quad\text{for }\vec v \in Z, j \in \{0, 1, 2\}.
    \end{gather*}
    Clearly, $\mathcal{F} \vDash \Lambda$. Moreover, by iterating \cref{claim:1},
    $g_1(\vec v, j) \mathrel Z g_2(\vec v, j)$. Conversely, for each $\vec v \in Z$, we have
    $g_k(\vec v, 0) = v_k$. Thus, $g_2g_1^{-1} = Z$, and $\mathcal{F}, g_1, g_2$ is an amalgam of
    $Z$. By \cref{l:126,span-to-subord}, the original span is also superamalgamable.
  \end{proof}
  By the strengthened version of \cref{crit:cip-root}, every logic satisfying the conditions of
  \cref{ex:inj-am} has CIP but not LIP. The converse fails. E.g., the logic of the two-element
  cluster $\mathcal{F} = (\{0, 1\}, \{0, 1\}^2)$ has CIP but the span
  $\mathcal{F}^* \hookleftarrow \{\emptyset, \{0\}, \{0, 1\}\} \hookrightarrow \mathcal{F}^*$ with
  identical embeddings has no superamalgam in $\mathrm{Alg}(\mathrm{Log\,} \mathcal{F})$.

\section*{Acknowledgements} I would like to thank my supervisor L.~D.~Beklemishev for valuable
discussions and insightful comments. I am also grateful to the participants of the modal and
algebraic logic seminar at Moscow State University for their feedback on an earlier version of the
work.

During the preparation of this work, the author used ChatGPT (OpenAI) to assist in searching for
counterexamples and polishing the exposition. The author takes full responsibility for the content
of the paper.

  \printbibliography
\end{document}